\documentclass[twoside,11pt]{article}
\usepackage{amsmath,amsthm,mathtools,bm}
\usepackage[preprint,abbrvbib]{jmlr2e}   
\usepackage{booktabs,array}
\graphicspath{{Figures/}}
\usepackage{tikz}
\usetikzlibrary{arrows.meta,positioning,calc,backgrounds,fit,decorations.pathreplacing}
\usepackage{xcolor}
\allowdisplaybreaks[2]
\newtheorem{thm}{Theorem}[section]

\newtheorem{lemma}[thm]{Lemma}

\newcommand{\T}{\mathbb T}
\newcommand{\R}{\mathbb R}
\newcommand{\Z}{\mathbb Z}
\newcommand{\N}{\mathbb N}
\newcommand{\PP}{\mathbb P}
\newcommand{\norm}[2]{\left\|#1\right\|_{#2}}
\newcommand{\wh}[1]{\hat{#1}}
\newcommand{\na}{\nabla}
\newcommand{\fr}{\frac}
\newcommand{\be}{\begin{equation}}
\newcommand{\ee}{\end{equation}}
\newcommand{\la}{\label}
\newcommand{\pa}{\partial}
\newcommand{\beg}{\begin}
\newcommand{\ov}{\overline}
\newcommand{\Lnorm}[2]{\left\lVert #1 \right\rVert_{L^{#2}}}
\newcommand{\LnormD}[3]{\left\lVert #1 \right\rVert_{L^{#2} \left({#3}\right)}}
\newcommand{\Hnorm}[2]{\left\lVert #1 \right\rVert_{H^{#2}}}
\newcommand{\HnormD}[3]{\left\lVert #1 \right\rVert_{H^{#2} \left({#3}\right)}}
\newcommand{\Wnorm}[3]{\left\lVert #1 \right\rVert_{W^{#2, #3}}}
\newcommand{\WnormD}[4]{\left\lVert #1 \right\rVert_{W^{#2, #3} \left({#4}\right)}}
\ShortHeadings{Periodic and Divergence-Free Neural Networks}{Abdo, Chai, Germany, Hu and Yang}
\firstpageno{1}

\title{Periodic and Divergence-Free Neural Networks: Approximation Theory and Applications to Nonlocal PDEs}

\author{\name Elie Abdo \email ea94@aub.edu.lb \\
       \addr Department of Mathematics\\
       American University of Beirut\\
       Beirut 1107-2020, Lebanon
       \AND
       \name Lihui Chai \email chailihui@mail.sysu.edu.cn \\
       \addr School of Mathematics\\
       Sun Yat-sen University\\
       Guangzhou 510275, China
       \AND
       \name Joe Germany \email jmg15@mail.aub.edu \\
       \addr Department of Mathematics and Department of Physics\\
       American University of Beirut\\
       Beirut 1107-2020, Lebanon
       \AND
       \name Ruimeng Hu \email rhu@ucsb.edu \\
       \addr Department of Mathematics and Department of Statistics and Applied Probability\\
       University of California\\
       Santa Barbara, CA 93106-3080, USA
       \AND
       \name Xu Yang \email xy6@ucsb.edu \\
       \addr Department of Mathematics\\
       University of California\\
       Santa Barbara, CA 93106-3080, USA}

\editor{}

\begin{document}

\maketitle

\begin{abstract}%
In this paper, we establish approximation theorems for two neural network constructions that strictly impose periodicity: Fourier Feature Networks and Fourier Truncation Networks. We prove Sobolev approximation results for both methods and study the approximation properties and limitations of sine-only features. We prove that the divergence-free versions of both constructions approximate periodic, divergence-free vector fields arbitrarily well in $H^m$ for every integer $m \geq 0$. We then derive generalization and total error estimates for the two-dimensional Navier--Stokes system and a fractional advection--diffusion equation, including the error caused by truncating the fractional Laplacian. Numerical experiments illustrate the approximation results and show that, for the Navier--Stokes equations, the exactly constrained networks are more accurate than a penalty-based physics-informed network of comparable size and cost in our experiments.
\end{abstract}


\section{Introduction}
\la{sec:introduction}

Scientific machine learning encompasses a range of approaches to modeling dynamical systems \citep{brunton2022data, karniadakis2021physics, wyder2026common, yermakov2026seismic}. Physics-informed neural networks approximate the solution of a partial differential equation by a network whose parameters are trained to make the residual of the equation small \citep{raissi2019physics}. The structural constraints of the problem, such as periodicity, incompressibility, or boundary conditions, are usually added to the loss as penalty terms, so they hold only as well as the optimizer enforces them. For many problems this is more than a cosmetic issue. The Leray projector and the fractional Laplacian are defined through Fourier series on the torus; applied to a network that is not exactly periodic, they act on a function with jumps across the boundary of the computational cell. The energy estimates behind a convergence proof also rely on exact cancellations: periodicity removes boundary terms in integrations by parts, and a divergence-free velocity removes the pressure and part of the transport term. A penalty only makes these terms small, and each must then be tracked in the analysis.

In this paper we build periodicity and incompressibility into the network itself and ask what this costs. Does the constrained network still approximate every target, together with the derivatives that a PDE residual requires? And once the constraints hold exactly, how much of the classical PDE theory carries over to the network? We study two ways of enforcing periodicity. The first modifies the input: each periodic coordinate enters the network only through sine and cosine features, as in Fourier Feature Networks \citep{tancik2020}, so the output inherits the period for every choice of weights. The second modifies the output: we keep the low Fourier modes of an ordinary network, a construction we call a Fourier Truncation Network. Composing either construction with a truncated Leray projector makes it divergence-free as well.

For the input construction, very little is needed. One sine and one cosine per periodic variable already suffice to approximate every smooth periodic function together with its derivatives, uniformly and in $W^{k,p}$. This answers, for tanh networks with fixed features, the question raised by \citet{dong2021}, who built periodic layers from cosines with trainable phases; the identity $\cos(r+\theta)=\cos\theta\cos r-\sin\theta\sin r$ shows that two fixed features carry the same information. The cosine, however, cannot be dropped. Networks with sine features alone still approximate in $L^p$ once two harmonics are present, but every sine feature vanishes at $0$ and $\pi$, so such a network takes the same values on two parallel slices of the torus. No number of sine harmonics overcomes this, and sine-only networks are dense neither uniformly nor in $H^s$ for $s>1/2$.

The output construction has a different character. The network underneath need not be periodic at all: Bessel's inequality controls the low Fourier modes of the error by its size on the cube, which gives approximation in every $H^m$. The price of a nonperiodic network appears only under differentiation, because differentiating the truncated series is not the same as truncating the derivative. Integrating by parts expresses the difference through the mismatch of the network and its normal derivatives on opposite faces, multiplied by powers of the cutoff; for the first derivative the bound is attained. Applying the truncated Leray projector to either construction then gives networks that are exactly periodic and divergence-free and approximate every such vector field in $H^m$.

These properties are what the PDE analysis needs. Following the framework of \citet{deryck2024} and \citet{hu2023}, we show that the residual-based generalization error can be made arbitrarily small and that it controls the error of the approximation, for the two-dimensional Navier--Stokes equations and for a fractional advection--diffusion equation. Because the constraints hold exactly, the estimates contain no divergence or boundary residuals, and they hold in every integer Sobolev norm. For the Navier--Stokes equations, the Leray projector also removes the pressure network from the residual, and a residual measured in the weaker norm $\dot H^{-1}$ already controls the velocity error. For the fractional equation, exact periodicity lets us apply the periodic fractional Laplacian to the network directly, truncated to finitely many modes; the resulting operator-truncation error appears explicitly in the estimate and decays with the regularity of the solution. This complements earlier work in which a periodic nonlocal operator is applied to a nonperiodic network and the resulting mismatch is estimated \citep{abdo2024pdeperspectiveapproximatingnonlocal}, and a related analysis for fractional diffusion on bounded domains based on spectral mollification \citep{abdo2026convergence}. We do not analyze the passage from the integral residuals to a sampled training loss, which is a separate quadrature question.

Numerical experiments support this picture. Sine-only networks reach, but do not beat, the $L^2$ lower bound predicted by the symmetry argument, and their $H^1$ error does not decrease with training; the boundary bound for the truncated series is attained in practice; and for the Navier--Stokes equations with multi-mode initial data, the exactly constrained networks were between $2.4$ and $9.5$ times more accurate than a penalty-based physics-informed network of comparable size and cost in our experiments.

Our work belongs to a broader effort to build the structure of a problem into the representation rather than the loss. Examples include Hamiltonian and Lagrangian neural networks and networks based on symplectic maps and integrators \citep{greydanus2019hamiltonian,cranmer2020lagrangian,zhong2019symplectic,chen2019symplectic,jin2020,tapley2024symplectic}, with applications to magnetic-field Poincar\'e maps and symbolic Hamiltonians \citep{burby2021fast,germany2026discovery}, as well as flux continuity and divergence-free representations for conservation laws \citep{jagtap2020conservative,richter2022}. Exact constraints have long played this role in classical numerical methods, for instance in projection methods and divergence-free finite elements for incompressible flow \citep{chorin1968,john2017}. Fourier features originated in kernel approximation \citep{rahimi2007} and are now widely used to reduce spectral bias \citep{tancik2020,wang2021,wang2021understanding,khodakarami2026spectral}, in applications ranging from fluid flows and natural convection to seismic wavefields \citep{sallam2023use,bounnah2025physics,song2023simulating}, and in extensions such as adaptive encodings, residual stacking, and adaptive Fourier bases \citep{liu2025diminishing,hou2025fourier,cooley2025}; periodic activation functions and their neural tangent kernels offer a related route \citep{sitzmann2020implicitneuralrepresentationsperiodic,saratchandran2024analyzingneuraltangentkernel}. Classical approximation theorems \citep{LESHNO1993861,hornik1991} provide the starting point for our approximation results. On the side of residual norms, our $\dot H^{-1}$ estimate connects to Fourier residual methods and robust variational PINNs \citep{taylor2023,rojas2024robust}, negative Sobolev losses for roughly forced equations \citep{baptista2025solving}, consistent losses and dual residuals for elliptic problems \citep{bonito2026convergence,choi2026robust}, and the conditioning and stochastic evaluation of $H^{-1}$ residual norms \citep{hofmann2026mitigating,marcondes2026random,monsuur2023}.

\subsection*{Notation and preliminary facts}\la{sec:notation}

Let $\mathrm T=\prod_{j=1}^l[T_j^1,T_j^2]$, with $T_j^1<T_j^2$, let $\Omega=(-\pi,\pi)^n$, and let $\T^n=\R^n/(2\pi\Z)^n$. We write $\mathbf t=(t_1,\ldots,t_l)\in\mathrm T$ and $\mathbf x=(x_1,\ldots,x_n)\in\Omega$. The variables $\mathbf t$ are not periodic. A periodic function is identified with its representative on the cube; we retain the notation $\Omega$ when periodic matching is not assumed. In particular, $H^m(\Omega)$ imposes no matching of opposite traces, whereas $H^s(\T^n)$ is the periodic Sobolev space.

We use ordinary Lebesgue measure and normalized Fourier coefficients,
\begin{equation}
 f_k:=\fr1{(2\pi)^n}\int_\Omega f(\mathbf x)e^{-ik\cdot\mathbf x}\,d\mathbf x,
 \qquad
 \HnormD{f}{s}{\T^n}^2:=(2\pi)^n\sum_{k\in\Z^n}(1+|k|^2)^s|f_k|^2.
 \la{eq:normalization}
\end{equation}
For distributions on $\T^n$, Fourier coefficients are defined by duality. For any $f\in L^2(\Omega)$, the finite sum $S_N(f)=\sum_{|k|\leq N}f_ke^{ik\cdot\mathbf x}$ is smooth and periodic, even if $f$ is not.

For an integer $m\geq0$, we use the norm
\begin{equation}
 \HnormD{f}{m}{\mathrm T\times\T^n}^2
 :=\sum_{|\alpha|\leq m}\int_{\mathrm T}
       \HnormD{\pa_{\mathbf t}^\alpha f(\mathbf t,\cdot)}{m-|\alpha|}{\T^n}^2\,d\mathbf t.
 \la{eq:spacetimenorm}
\end{equation}
It is equivalent to the usual Sobolev norm obtained by summing derivatives of total order at most $m$. On $\mathrm T\times\Omega$, we use the usual weak-derivative norm without periodic matching conditions. When $l=0$, the nonperiodic variables and their integrals are omitted. The spatial Fourier operators commute with differentiation in $\mathbf t$. They also commute with spatial differentiation on periodic Sobolev functions; Section~\ref{sec:ftn} treats the boundary terms when the underlying function is not periodic.

In the PDE applications, $\Lambda=(-\Delta)^{1/2}$, and on mean-zero functions we write
\begin{equation}
 \Lnorm{\Lambda^sf}{2}^2=\norm{f}{\dot H^s}^2
 :=(2\pi)^n\sum_{k\ne0}|k|^{2s}|f_k|^2.
\end{equation}
Negative powers are used only in Section~\ref{subsec:NSenergy}, for mean-free functions; a nonzero conserved velocity mean may be removed by a Galilean change of variables. The main estimates retain the full $H^s$ norm.

We use Hornik's simultaneous approximation theorem \citep[Theorem~3]{hornik1991}: on a closed box, a tanh network with one hidden layer and a linear output can uniformly approximate a $C^k$ function together with its partial derivatives through order $k$.

Throughout the paper, $C$ denotes a constant whose value may change from one line to the next. We specify its dependence in each estimate.

\section{Fourier Feature Networks}
\la{sec:ffn}

In this section, we first prove a Sobolev approximation theorem for the standard Fourier Feature Networks, which include both sine and cosine features in their initial mapping. We then prove an $L^p$-periodic, $W^{k,p}$-nonperiodic approximation theorem for Fourier Feature Networks with sine features only, and explain why this result does not extend to spatial Sobolev norms of order above $1/2$.

We start by proving the approximation theorems with the periodic variables lying on the torus $\T^n$, represented by $[-\pi,\pi]^n$.

\subsection{Standard Fourier Feature Networks}

\beg{thm}\la{thm:ffn}
Let $\mathrm{T}:=\prod_{j=1}^l[T_j^1,T_j^2]$. Let $k\geq0$ be an integer and let $q=q(\mathbf t,\mathbf x)\in C^k(\mathrm{T}\times\T^n)$, where $\mathbf t=(t_1,\ldots,t_l)\in\mathrm{T}$ and $\mathbf x=(x_1,\ldots,x_n)\in\T^n$. Assume that $q$ is $2\pi$-periodic in each variable in $\mathbf x$, i.e.,
\begin{equation}
 q(\mathbf t,\mathbf x+2\pi e_j)=q(\mathbf t,\mathbf x),
\end{equation}
where $\{e_j\}$ is the standard basis of $\R^n$; the derivatives through order $k$ are also periodic. For $N\in\N$, we define the feature map
\begin{equation}
 \widetilde\phi_N(r):=(\sin(r),\sin(2r),\ldots,\sin(Nr),
                         \cos(r),\cos(2r),\ldots,\cos(Nr))
 \la{eq:standardfeatures}
\end{equation}
and the vector-valued periodic embedding
\begin{equation}
 \widetilde\Phi_N(\mathbf t,\mathbf x)
 :=\big(\mathbf t,(\widetilde\phi_N(x_1),\ldots,\widetilde\phi_N(x_n))\big).
\end{equation}
Let $1\leq p\leq\infty$ and let $\varepsilon>0$. Then, for every $N\geq1$, there exists a two-layer tanh neural network $\wh{Q}:\mathrm{T}\times\R^{2Nn}\to\R$, with one hidden layer and a linear output, such that
\begin{equation}
 \WnormD{q-\wh{Q}\circ\widetilde\Phi_N}{k}{p}{\mathrm{T} \times \T^n}<\varepsilon.
 \la{eq:ffn}
\end{equation}
\end{thm}
\beg{proof}
Fix $\varepsilon>0$. We first prove the result for $N=1$.

\textbf{Step 1. Finding a trigonometric approximation.}
Let $p_M$ be the rectangular Fej\'er mean of $q$ in the periodic
variables $\mathbf x$, with $\mathbf t$ held fixed. It is given by
\begin{equation}
  p_M(\mathbf t,\mathbf x)
  = \sum_{\substack{\kappa\in\Z^n\\|\kappa_j|\leq M,\ 1\leq j\leq n}}
  \left(\prod_{j=1}^n\left(1-\fr{|\kappa_j|}{M+1}\right)\right)
  q_\kappa(\mathbf t)e^{i\kappa\cdot\mathbf x}.
  \la{eq:fejer-polynomial}
\end{equation}

The Fej\'er mean at $(\mathbf t,\mathbf x)$ is a weighted average
of the values $q(\mathbf t,\mathbf x-\mathbf y)$ over
$\mathbf y\in\T^n$. The weights depend only on $\mathbf y$, so
differentiating under the integral shows that $\pa^\beta p_M$
is the Fej\'er mean of $\pa^\beta q$ for every $|\beta|\leq k$.
As $M\to\infty$, the total weight outside any fixed neighborhood
of $\mathbf y=0$ tends to zero \citep{katznelson2004}.

By continuity on the compact product $\mathrm{T}\times\T^n$,
the difference between $\pa^\beta q(\mathbf t,\mathbf x-\mathbf y)$
and $\pa^\beta q(\mathbf t,\mathbf x)$ is uniformly small for
$\mathbf y$ near zero. The contribution from the remaining shifts
tends to zero because $\pa^\beta q$ is bounded and the weight of
those shifts tends to zero. Thus
\begin{equation}
  \LnormD{\pa^\beta(q-p_M)}{\infty}{\mathrm{T}\times\T^n}
  \longrightarrow 0
  \qquad\text{as }M\to\infty.
  \la{eq:fejer}
\end{equation}
Since there are finitely many multi-indices with $|\beta|\leq k$,
we can choose $M$ large enough that
\begin{equation}
  \max_{|\beta|\leq k}
  \LnormD{\pa^\beta(q-p_M)}{\infty}{\mathrm{T}\times\T^n}
  < \fr{\varepsilon}{2}.
  \la{eq:ffn-first-error}
\end{equation}

\textbf{Step 2. Defining $Q$.}
Having $M$, we define a map $Q$ which takes in an augmented number of inputs for the periodic variables $\mathbf x$. Write
\begin{equation}
 p_M(\mathbf t,\mathbf x)=\sum_{|\kappa|_\infty\leq M}a_\kappa(\mathbf t)e^{i\kappa\cdot\mathbf x}.
\end{equation}
The identities $e^{ix_j}=\cos(x_j)+i\sin(x_j)$ and $e^{-ix_j}=\cos(x_j)-i\sin(x_j)$ allow us to define
\begin{equation}
 Q\big(\mathbf t,(x_j^1,x_j^2)_{1\leq j\leq n}\big)
 :=\operatorname{Re}\sum_{|\kappa|_\infty\leq M}a_\kappa(\mathbf t)
 \prod_{j=1}^n(x_j^2+ix_j^1)^{\kappa_j^+}
                 (x_j^2-ix_j^1)^{\kappa_j^-},
 \la{eq:polynomiallift}
\end{equation}
where $\kappa_j^+=\max\{\kappa_j,0\}$ and $\kappa_j^-=\max\{-\kappa_j,0\}$. Then $Q$ is polynomial in the augmented variables and $C^k$ in $\mathbf t$. By construction,
\begin{equation}
 (Q\circ\widetilde\Phi_1)(\mathbf t,\mathbf x)
 =Q\big(\mathbf t,(\sin(x_j),\cos(x_j))_{1\leq j\leq n}\big)
 =p_M(\mathbf t,\mathbf x).
 \la{eq:ffn-helper-identity}
\end{equation}

\textbf{Step 3. Change of variable.}
We define
\begin{equation}
 B:=\mathrm{T}\times([-1,1]\times[-1,1])^n
\end{equation}
to be the domain of the inputs to the neural network. By Hornik's theorem \citep[Theorem 3]{hornik1991}, there is a two-layer network $\wh{Q}$ such that
\begin{equation}
 \max_{|\gamma|\leq k}\LnormD{\pa^\gamma(Q-\wh{Q})}{\infty}{B}<\eta,
 \la{eq:ffn-helper-error}
\end{equation}
where $\eta>0$ will be chosen below. Here the coefficient functions of $Q$ can be extended across the nonperiodic faces of $\mathrm{T}$ before applying the approximation theorem.

To estimate the derivatives after the change of variable, we first write
\be\begin{aligned}
 \pa_{x_j}\big((Q-\wh{Q})\circ\widetilde\Phi_1\big)
 ={}&\big(\pa_{x_j^1}(Q-\wh{Q})\big)\circ\widetilde\Phi_1\cos(x_j)
 \\
 &-\big(\pa_{x_j^2}(Q-\wh{Q})\big)\circ\widetilde\Phi_1\sin(x_j).
\end{aligned}\ee
Applying the chain rule repeatedly, and using that all derivatives of sine and cosine are bounded by one, we obtain
\be\begin{aligned}
 &\max_{|\beta|\leq k}
 \LnormD{\pa^\beta\big((Q-\wh{Q})\circ\widetilde\Phi_1\big)}{\infty}{\mathrm{T}\times\T^n}
 \\
 &\qquad\leq C_{k,l,n}\max_{|\gamma|\leq k}
             \LnormD{\pa^\gamma(Q-\wh{Q})}{\infty}{B}
 <C_{k,l,n}\eta.
 \la{eq:ffn-composition-error}
\end{aligned}\ee
The derivatives in the nonperiodic variables act directly on $Q-\wh{Q}$, since $\widetilde\Phi_1$ leaves $\mathbf t$ unchanged. Choosing $\eta<\varepsilon/(2C_{k,l,n})$ makes the last expression less than $\varepsilon/2$.

\textbf{Step 4. Conclusion.}
Finally, using $p_M=Q\circ\widetilde\Phi_1$, the triangle inequality, and the bounds \eqref{eq:ffn-first-error} and \eqref{eq:ffn-composition-error}, we have
\be\begin{aligned}
 &\max_{|\beta|\leq k}
 \LnormD{\pa^\beta(q-\wh{Q}\circ\widetilde\Phi_1)}{\infty}{\mathrm{T}\times\T^n}
 \\
 &\quad\leq\max_{|\beta|\leq k}\LnormD{\pa^\beta(q-p_M)}{\infty}{\mathrm{T}\times\T^n}
 +\max_{|\beta|\leq k}
 \LnormD{\pa^\beta\big((Q-\wh{Q})\circ\widetilde\Phi_1\big)}{\infty}{\mathrm{T}\times\T^n}
 \\
 &\quad<\fr\varepsilon2+\fr\varepsilon2=\varepsilon.
\end{aligned}\ee
For $p<\infty$, integrating the derivative bounds gives
\begin{equation}
 \Wnorm{q-\wh{Q}\circ\widetilde\Phi_1}{k}{p}^p
 \leq\binom{l+n+k}{k}\operatorname{vol}(\mathrm{T}\times\T^n)
 \left(\max_{|\beta|\leq k}
 \Lnorm{\pa^\beta(q-\wh{Q}\circ\widetilde\Phi_1)}{\infty}\right)^p.
\end{equation}
Since the uniform derivative error can be made arbitrarily small, this proves \eqref{eq:ffn} for every $1\leq p\leq\infty$. For $N>1$, we set the weights on the additional features to zero, obtaining the same approximation with input map $\widetilde\Phi_N$.
\end{proof}

\beg{rem}\la{rem:ffn-sobolev}
The approximation result also holds for $q\in H^k(\mathrm{T}\times\T^n)$ without assuming that $q$ is $C^k$. Indeed, for $\varepsilon>0$, we first choose a smooth periodic function $q_\varepsilon$ such that
\begin{equation}
 \HnormD{q-q_\varepsilon}{k}{\mathrm{T}\times\T^n}<\fr\varepsilon2.
\end{equation}
Applying Theorem~\ref{thm:ffn} to $q_\varepsilon$ and using the triangle inequality, we reach
\begin{equation}
 \HnormD{q-\wh{Q}\circ\widetilde\Phi_N}{k}{\mathrm{T}\times\T^n}
 \leq\HnormD{q-q_\varepsilon}{k}{\mathrm{T}\times\T^n}
 +\HnormD{q_\varepsilon-\wh{Q}\circ\widetilde\Phi_N}{k}{\mathrm{T}\times\T^n}<\varepsilon.
\end{equation}
The same argument gives approximation in fractional spatial Sobolev norms, by smooth approximation followed by the theorem at a sufficiently high integer order.
\end{rem}

\subsection{Fourier Feature Networks with sine features only}
\la{subsec:sine}

We now replace the sine--cosine features by sine features only. For $N\in\N$, define the scalar periodic feature map and the corresponding embedding
\begin{equation}
 \begin{aligned}
 \phi_N(r)&:=2\left(\sin(r),-\fr{\sin(2r)}2,\ldots,
                         \fr{(-1)^{N+1}\sin(Nr)}N\right),\\
 \Phi_N(\mathbf t,\mathbf x)
 &:=\big(\mathbf t,(\phi_N(x_1),\ldots,\phi_N(x_n))\big).
 \end{aligned}
 \la{eq:sinefeatures}
\end{equation}
The scaling is the one for which the summed features form the Fourier series of the identity on $(-\pi,\pi)$; it plays no role below.

\beg{thm}\la{thm:sine}
Let $\mathrm{T}:=\prod_{j=1}^l[T_j^1,T_j^2]$, let $k\geq0$ be an integer, let $1\leq p<\infty$, and let $q\in C^k(\mathrm{T}\times\T^n)$ be $2\pi$-periodic in each spatial variable together with its derivatives through order $k$. For every $N\geq2$ and $\varepsilon>0$, there is a tanh neural network $\wh{Q}$ with one hidden layer and a linear output such that
\begin{equation}
 \sum_{|\alpha|\leq k}
 \LnormD{\pa_{\mathbf t}^\alpha(q-\wh{Q}\circ\Phi_N)}{p}{\mathrm{T}\times\T^n}^p
 <\varepsilon.
 \la{eq:sine-approximation}
\end{equation}
When $l=0$, the sum is read as the single term $\LnormD{q-\wh{Q}\circ\Phi_N}{p}{\T^n}^p$.
\end{thm}
\beg{proof}
\textbf{Step 1. Polynomial approximation in the standard features.} As in the proof of Theorem~\ref{thm:ffn}, choose a Fej\'er polynomial $p_M$ approximating $q$ and its time derivatives uniformly, and write
\begin{equation}
 p_M(\mathbf t,\mathbf x)=G\big({\mathbf t},(\sin x_j,\cos x_j)_{j=1}^n\big),
\end{equation}
where $G$ is polynomial in the feature variables and $C^k$ in ${\mathbf t}$. This first error can be made arbitrarily small in the norm of \eqref{eq:sine-approximation}.

\textbf{Step 2. Recovering cosine almost everywhere.} For $\delta>0$, the smooth function $c_\delta(y,z)=yz/(2(y^2+\delta^2))$ satisfies, by the angle-doubling identity,
\begin{equation}
 c_\delta(\sin r,\sin(2r))
 =\fr{\sin^2r}{\sin^2r+\delta^2}\cos r.
\end{equation}
Its modulus is at most one, and it tends to $\cos r$ as $\delta\to0$ at every $r$ with $\sin r\ne0$. Consequently, as $\delta\to0$,
\begin{equation}
 G\big({\mathbf t},(\sin x_j,c_\delta(\sin x_j,\sin(2x_j)))_j\big)
 \longrightarrow p_M(\mathbf t,\mathbf x)
\end{equation}
almost everywhere, together with every time derivative of order at most $k$. These functions are bounded by the suprema of the corresponding derivatives of $G$ on $\mathrm T\times[-1,1]^{2n}$, independently of $\delta$, so dominated convergence gives convergence in each $L^p$ norm.

\textbf{Step 3. Network approximation.} The first two features of $\phi_N(x_j)$ are $2\sin x_j$ and $-\sin(2x_j)$. The function
\begin{equation}
 G_\delta\big({\mathbf t},(y_j,z_j)_j\big)
 =G\big({\mathbf t},(y_j/2,c_\delta(y_j/2,-z_j))_j\big)
\end{equation}
is $C^k$ on $\mathrm T\times([-2,2]\times[-1,1])^n$. Approximate $G_\delta$ and its time derivatives uniformly there by a tanh network, assigning zero weights to the remaining features of $\phi_N$. Since $\Phi_N$ leaves ${\mathbf t}$ unchanged, this carries over to the norm of \eqref{eq:sine-approximation}.

\textbf{Step 4. Conclusion.} Choosing the polynomial, then $\delta$, then the network so that each of the three errors is below $\varepsilon^{1/p}/3$, the triangle inequality proves the result.
\end{proof}

\beg{rem}\la{rem:onesine}
One sine harmonic does not give the same density. In one dimension, every function of $\sin x$ is invariant under $x\mapsto\pi-x$ on the circle, whereas $\cos x$ changes sign. For $1\leq p<\infty$, convexity gives $\fr12\big(|a-b|^p+|-a-b|^p\big)\geq|a|^p$. Applying this at the two reflected points and integrating shows that the $L^p$ distance from $\cos x$ to any function of $\sin x$ is at least $\Lnorm{\cos x}{p}$.
\end{rem}

\beg{prop}\la{prop:obstruction}
Every continuous network $v=\wh{Q}\circ\Phi_N$ satisfies
\begin{equation}
 v(\mathbf t,\mathbf x_{j=0})=v(\mathbf t,\mathbf x_{j=\pi}).
\end{equation}
Consequently, this family is not dense in $C^0(\mathrm{T}\times\T^n)$, nor in $L^2(\mathrm{T};H^s(\T^n))$ for $s>1/2$.
\end{prop}
\beg{proof}
We observe that our feature map $\phi_N$ has the property that $\phi_N(0)=\phi_N(\pi)=\phi_N(-\pi)$, since all sine features vanish at these points. Consequently, every network of the form $\wh{Q}\circ\Phi_N$ has the same values on the two indicated slices. However, the target function may not have this constraint. For example, taking $q(\mathbf t,\mathbf x)=\cos(x_j)$, we have $q(\mathbf t,\mathbf x_{j=0})=1$ and $q(\mathbf t,\mathbf x_{j=\pi})=-1$. Hence,
\begin{equation}
 \LnormD{q-\wh{Q}\circ\Phi_N}{\infty}{\mathrm{T}\times\T^n}
 \geq\fr12\left|q(\mathbf t,\mathbf x_{j=0})-q(\mathbf t,\mathbf x_{j=\pi})\right|=1.
\end{equation}
For $s>1/2$, the trace maps from $H^s(\T^n)$ to $L^2$ on these coordinate slices are continuous. Thus convergence in $L^2(\mathrm{T};H^s(\T^n))$ would imply convergence of both traces, contradicting their equality for every network in this family.
\end{proof}

\beg{rem}
This limitation does not apply to sine--cosine features, which represent the trigonometric approximation of $q$ directly.
\end{rem}

\paragraph{Other periodic domains.} If $q$ is periodic on $X:=\prod_{j=1}^n[P_j^1,P_j^2]$ with periods $P_j^2-P_j^1$, the affine change of variables $\widetilde x_j:=\big(x_j-\tfrac{P_j^1+P_j^2}{2}\big)\tfrac{2\pi}{P_j^2-P_j^1}$ maps $X$ onto $[-\pi,\pi]^n$. Applying Theorems~\ref{thm:ffn} and~\ref{thm:sine} to $\widetilde q(\mathbf t,\widetilde{\mathbf x}):=q(\mathbf t,\mathbf x)$ and composing with this map gives the same conclusions on $\mathrm T\times X$; the errors change only by the fixed factors coming from $\pa_{x_j}=\tfrac{2\pi}{P_j^2-P_j^1}\pa_{\widetilde x_j}$ and from the Jacobian of the change of variables.

\section{Fourier Truncation Networks}
\la{sec:ftn}

We now consider an alternative architecture based on computing the truncated Fourier series of a standard neural network $\wh{q}$. We prove an approximation result for these networks in $H^m$ for every integer $m\geq0$, including $L^2$ when $m=0$. Afterwards, we study the difference between projecting a derivative and differentiating the projected function. Successive integrations by parts express it through the values of $\wh{q}$ and its derivatives on opposite faces.

We recall that, for a function $q:\mathrm{T}\times\T^n\to\R$, we define the truncated Fourier series approximation of $q$ up to $N$ by
\begin{equation}
 S_N(q)(\mathbf t,\mathbf x)=\sum_{|k|\leq N}q_k(\mathbf t)e^{ik\cdot\mathbf x},
 \qquad
 q_k(\mathbf t)=\fr1{(2\pi)^n}\int_{\T^n}q(\mathbf t,\mathbf x)e^{-ik\cdot\mathbf x}\,d\mathbf x.
 \la{eq:ftn-definition}
\end{equation}
The $\mathbf t$-dependence of the Fourier coefficients is omitted if all the variables are periodic. The same definition applies to a function on the ordinary cube $\Omega=(-\pi,\pi)^n$, by integrating over $\Omega$. In particular, we can define $S_N(\wh{q})$ even when $\wh{q}$ is not periodic. The resulting output is periodic, since every term in the finite sum is periodic.

\subsection{Approximation using Bessel's inequality}

We first prove a proposition on the approximation of periodic functions by their Fourier series in Sobolev spaces, with a quantitative rate.

\beg{prop}\la{prop:fouriertail}
Let $s\leq m$ be real numbers, let $N\in\N$, and let $f\in H^m(\T^n)$. Then,
\begin{equation}
 \HnormD{f-S_N(f)}{s}{\T^n}^2
 \leq(1+N^2)^{s-m}\HnormD{f}{m}{\T^n}^2.
 \la{eq:tailestimate}
\end{equation}
For every $f\in H^s(\T^n)$, the difference $f-S_N(f)$ tends to zero in $H^s(\T^n)$ as $N\to\infty$.
\end{prop}
\beg{proof}
Fix $N\in\N$. For $|k|>N$ and $s\leq m$, we can write
\begin{equation}
 (1+|k|^2)^s=(1+|k|^2)^m(1+|k|^2)^{s-m}
 \leq(1+|k|^2)^m(1+N^2)^{s-m}.
\end{equation}
Thus, using the Fourier series representation of Sobolev norms, we obtain
\be\begin{aligned}
 \HnormD{f-S_N(f)}{s}{\T^n}^2
 &=(2\pi)^n\sum_{|k|>N}(1+|k|^2)^s|f_k|^2
 \\
 &\leq(1+N^2)^{s-m}(2\pi)^n\sum_{|k|>N}(1+|k|^2)^m|f_k|^2
 \\
 &\leq(1+N^2)^{s-m}\HnormD{f}{m}{\T^n}^2.
\end{aligned}\ee
If we only assume $f\in H^s(\T^n)$, the first sum is the tail of a convergent series, and therefore tends to zero as $N\to\infty$.
\end{proof}

We now consider the problem of finding a neural network $\wh{q}$ such that its periodized version $S_N(\wh{q})$ approximates $q$ up to arbitrary accuracy in $H^m$. The main estimate follows directly from Bessel's inequality. For every $f\in L^2(\Omega)$ and $s\geq0$, we have
\be\begin{aligned}
 \HnormD{S_N(f)}{s}{\T^n}^2
 &=(2\pi)^n\sum_{|k|\leq N}(1+|k|^2)^s|f_k|^2
 \\
 &\leq(1+N^2)^s(2\pi)^n\sum_{|k|\leq N}|f_k|^2
 \\
 &\leq(1+N^2)^s\LnormD{f}{2}{\Omega}^2.
 \la{eq:besselbernstein}
\end{aligned}\ee
Bessel's inequality holds for every $L^2$ function on the cube, with no matching on opposite faces, so it applies to $q-\wh{q}$ for a nonperiodic $\wh{q}$.

\beg{thm}[$H^m$ approximation theorem]\la{thm:ftn}
Let $\varepsilon>0$, let $m\geq0$ be an integer, and let $q\in H^m(\mathrm{T}\times\T^n)$. Then, there exist $N\in\N$ and a two-layer tanh neural network $\wh{q}$ such that
\begin{equation}
 \HnormD{q-S_N(\wh{q})}{m}{\mathrm{T}\times\T^n}^2<\varepsilon.
\end{equation}
More precisely, for every $N$ and every smooth network $\wh{q}$,
\begin{equation}
 \HnormD{q-S_N(\wh{q})}{m}{\mathrm{T}\times\T^n}^2
 \leq\HnormD{q-S_N(q)}{m}{\mathrm{T}\times\T^n}^2
 +(1+N^2)^m\HnormD{q-\wh{q}}{m}{\mathrm{T}\times\Omega}^2.
 \la{eq:ftnspacetime}
\end{equation}
\end{thm}
\beg{proof}
Fix $\varepsilon>0$. We first choose $N$ to approximate $q$ by its Fourier partial sum, and then choose the underlying network $\wh{q}$.

\textbf{Step 1. Finding $N$.}
Since $S_N$ acts only on the spatial variables, it commutes with $\pa_{\mathbf t}^\alpha$. Using the norm defined in \eqref{eq:spacetimenorm}, we obtain
\be\begin{aligned}
 &\HnormD{q-S_N(q)}{m}{\mathrm{T}\times\T^n}^2
 \\
 &\quad=\sum_{|\alpha|\leq m}\int_{\mathrm{T}}
 \HnormD{\pa_{\mathbf t}^\alpha q-S_N(\pa_{\mathbf t}^\alpha q)}{m-|\alpha|}{\T^n}^2\,d\mathbf t
 \\
 &\quad=(2\pi)^n\sum_{|\alpha|\leq m}\int_{\mathrm{T}}
 \sum_{|k|>N}(1+|k|^2)^{m-|\alpha|}
       |(\pa_{\mathbf t}^\alpha q)_k(\mathbf t)|^2\,d\mathbf t.
 \la{eq:ftn-tail-expanded}
\end{aligned}\ee
These identities hold for weak derivatives as well, by smooth approximation. Since $q\in H^m(\mathrm{T}\times\T^n)$, the last expression tends to zero as $N\to\infty$. We choose $N$ such that
\begin{equation}
 \HnormD{q-S_N(q)}{m}{\mathrm{T}\times\T^n}^2<\fr\varepsilon2.
 \la{eq:ftn-Hm-tail}
\end{equation}
If $q\in H^{m+r}(\mathrm{T}\times\T^n)$ for an integer $r\geq1$, Proposition~\ref{prop:fouriertail} applied to each term of \eqref{eq:ftn-tail-expanded} gives
\begin{equation}
 \HnormD{q-S_N(q)}{m}{\mathrm{T}\times\T^n}^2
 \leq(1+N^2)^{-r}\HnormD{q}{m+r}{\mathrm{T}\times\T^n}^2.
\end{equation}

\textbf{Step 2. Studying the $H^m$ difference of $S_N(q)$ and $S_N(\wh{q})$.}
Applying \eqref{eq:besselbernstein} to $\pa_{\mathbf t}^\alpha(q-\wh{q})$, we have
\be\begin{aligned}
 &\HnormD{S_N(q)-S_N(\wh{q})}{m}{\mathrm{T}\times\T^n}^2
 \\
 &\quad=\sum_{|\alpha|\leq m}\int_{\mathrm{T}}
 \HnormD{S_N(\pa_{\mathbf t}^\alpha(q-\wh{q}))}{m-|\alpha|}{\T^n}^2\,d\mathbf t
 \\
 &\quad\leq\sum_{|\alpha|\leq m}(1+N^2)^{m-|\alpha|}
 \LnormD{\pa_{\mathbf t}^\alpha(q-\wh{q})}{2}{\mathrm{T}\times\Omega}^2
 \\
 &\quad\leq(1+N^2)^m\HnormD{q-\wh{q}}{m}{\mathrm{T}\times\Omega}^2.
 \la{eq:ftn-network-expanded}
\end{aligned}\ee
Having fixed $N$, we use smooth approximation on the ordinary box followed by the approximation theorem for tanh neural networks to choose $\wh{q}$ such that
\begin{equation}
 \HnormD{q-\wh{q}}{m}{\mathrm{T}\times\Omega}^2
 <\fr\varepsilon{2(1+N^2)^m}.
 \la{eq:ftn-Hm-network}
\end{equation}

\textbf{Step 3. Conclusion.}
We add and subtract $S_N(q)$. The Fourier modes of $q-S_N(q)$ have $|k|>N$, while those of $S_N(q)-S_N(\wh{q})$ have $|k|\leq N$. The two terms are therefore orthogonal in the Sobolev norm, also after taking any of the time derivatives in \eqref{eq:spacetimenorm}. Hence,
\be\begin{aligned}
 \HnormD{q-S_N(\wh{q})}{m}{\mathrm{T}\times\T^n}^2
 &=\HnormD{q-S_N(q)}{m}{\mathrm{T}\times\T^n}^2
 \\
 &\quad+\HnormD{S_N(q)-S_N(\wh{q})}{m}{\mathrm{T}\times\T^n}^2
 \\
 &\leq\HnormD{q-S_N(q)}{m}{\mathrm{T}\times\T^n}^2
 +(1+N^2)^m\HnormD{q-\wh{q}}{m}{\mathrm{T}\times\Omega}^2
 \\
 &<\fr\varepsilon2+\fr\varepsilon2=\varepsilon,
\end{aligned}\ee
where we used \eqref{eq:ftn-Hm-tail}, \eqref{eq:ftn-network-expanded}, and \eqref{eq:ftn-Hm-network}. This proves the theorem.
\end{proof}

The approximation theorem does not require any boundary condition on the underlying network. We now study what additional information can be obtained by keeping the boundary terms when integrating by parts.

\subsection{The mismatch at opposite boundaries}

For a smooth function $f$ on $\overline\Omega$, we write
\be\begin{aligned}
 [f]_j(\mathbf x_{\ne j})
 :={}&f(x_1,\ldots,x_{j-1},\pi,x_{j+1},\ldots,x_n)
 \\
 &-f(x_1,\ldots,x_{j-1},-\pi,x_{j+1},\ldots,x_n),
 \la{eq:face-mismatch}
\end{aligned}\ee
where $\mathbf x_{\ne j}$ denotes the remaining $n-1$ coordinates. Thus $[f]_j$ is the difference between the values of $f$ on the two opposite faces $x_j=\pi$ and $x_j=-\pi$, with the other coordinates fixed. We call this difference the boundary mismatch in the $j$-th coordinate. It is a function of the remaining coordinates, and its size is measured by its $L^2$ norm on $(-\pi,\pi)^{n-1}$. When $n=1$, the mismatch is the number $f(\pi)-f(-\pi)$.

A periodic target $q$ satisfies $[q]_j=0$. The underlying network $\wh{q}$ need not satisfy $[\wh{q}]_j=0$, even if it approximates $q$ well in the interior. The Fourier output $S_N(\wh{q})$, however, always has equal values on opposite faces. Thus the mismatch considered here belongs to $\wh{q}$ before Fourier truncation; it is not a failure of periodicity of the final output. We will show that it determines the difference between $S_N(\pa_{x_j}\wh{q})$ and $\pa_{x_j}S_N(\wh{q})$.

\beg{prop}\la{prop:first-boundary-identity}
Let $f\in C^1(\overline\Omega)$ and let $1\leq j\leq n$. Then,
\begin{equation}
 S_N(\pa_{x_j}f)-\pa_{x_j}S_N(f)
 =\fr1{2\pi}\sum_{|k|\leq N}(-1)^{k_j}([f]_j)_{k_{\ne j}}e^{ik\cdot\mathbf x},
 \la{eq:first-boundary-identity}
\end{equation}
where $([f]_j)_{k_{\ne j}}$ are the Fourier coefficients of $[f]_j$ in the remaining variables. Moreover,
\begin{equation}
 \LnormD{S_N(\pa_{x_j}f)-\pa_{x_j}S_N(f)}{2}{\T^n}^2
 \leq\fr{2N+1}{2\pi}\LnormD{[f]_j}{2}{(-\pi,\pi)^{n-1}}^2.
 \la{eq:first-boundary-bound}
\end{equation}
\end{prop}
\beg{proof}
Fix $j$. Integrating by parts in $x_j$, we have
\be\begin{aligned}
 (\pa_{x_j}f)_k
 &=\fr1{(2\pi)^n}\int_\Omega\pa_{x_j}f(\mathbf x)e^{-ik\cdot\mathbf x}\,d\mathbf x
 \\
 &=ik_jf_k+\fr{(-1)^{k_j}}{(2\pi)^n}
 \int_{(-\pi,\pi)^{n-1}}[f]_j(\mathbf x_{\ne j})
               e^{-ik_{\ne j}\cdot\mathbf x_{\ne j}}\,d\mathbf x_{\ne j}
 \\
 &=ik_jf_k+\fr{(-1)^{k_j}}{2\pi}([f]_j)_{k_{\ne j}}.
 \la{eq:one-integration}
\end{aligned}\ee
Here $e^{-ik_j\pi}=e^{ik_j\pi}=(-1)^{k_j}$, and we use the normalization
\begin{equation}
 ([f]_j)_{k_{\ne j}}=\fr1{(2\pi)^{n-1}}
 \int_{(-\pi,\pi)^{n-1}}[f]_j(\mathbf x_{\ne j})
                      e^{-ik_{\ne j}\cdot\mathbf x_{\ne j}}\,d\mathbf x_{\ne j}.
\end{equation}
Multiplying \eqref{eq:one-integration} by $e^{ik\cdot\mathbf x}$ and summing over $|k|\leq N$ gives \eqref{eq:first-boundary-identity}.

Next, by orthogonality, we obtain
\be\begin{aligned}
 &\LnormD{S_N(\pa_{x_j}f)-\pa_{x_j}S_N(f)}{2}{\T^n}^2
 \\
 &\quad=(2\pi)^{n-2}\sum_{|k|\leq N}|([f]_j)_{k_{\ne j}}|^2
 \\
 &\quad\leq(2\pi)^{n-2}\sum_{\ell=-N}^N
                         \sum_{k_{\ne j}\in\Z^{n-1}}|([f]_j)_{k_{\ne j}}|^2
 \\
 &\quad\leq\fr{2N+1}{2\pi}\LnormD{[f]_j}{2}{(-\pi,\pi)^{n-1}}^2.
\end{aligned}\ee
In the last step, we used Bessel's inequality in the remaining coordinates. Only the sum in the normal frequency $k_j$ contributes the factor $2N+1$. Thus we do not obtain a factor of order $N^n$ by counting all the spatial modes separately.
\end{proof}

For $f(x)=x$ on $[-\pi,\pi]$, one has $\LnormD{S_N(f')-(S_N(f))'}2\T^2=2\pi(2N+1)=\fr{2N+1}{2\pi}|f(\pi)-f(-\pi)|^2$, so equality holds in \eqref{eq:first-boundary-bound} and its dependence on $N$ cannot be improved.

We now apply this estimate to the underlying network $\wh{q}$. Summing over $j$ and integrating over $\mathrm{T}$, we obtain
\be\begin{aligned}
 &\LnormD{S_N(\na\wh{q})-\na S_N(\wh{q})}{2}{\mathrm{T}\times\T^n}^2
 \\
 &\quad\leq\fr{2N+1}{2\pi}\sum_{j=1}^n
        \LnormD{[\wh{q}]_j}{2}{\mathrm{T}\times(-\pi,\pi)^{n-1}}^2.
 \la{eq:boundary-discrepancy}
\end{aligned}\ee
Noting that $q$ is periodic, we have $q(\cdot,x_j=\pi)=q(\cdot,x_j=-\pi)$. So, we can estimate the boundary difference by adding and subtracting $q$ on the two faces:
\be\begin{aligned}
 \LnormD{[\wh{q}]_j}{2}{\mathrm{T}\times(-\pi,\pi)^{n-1}}^2
 &\leq2\LnormD{(q-\wh{q})(\cdot,x_j=\pi)}{2}{\mathrm{T}\times(-\pi,\pi)^{n-1}}^2
 \\
 &\quad+2\LnormD{(q-\wh{q})(\cdot,x_j=-\pi)}{2}{\mathrm{T}\times(-\pi,\pi)^{n-1}}^2
 \\
 &\leq C\int_{\mathrm{T}}\HnormD{(q-\wh{q})(\mathbf t,\cdot)}1\Omega^2\,d\mathbf t.
 \la{eq:mismatch-trace}
\end{aligned}\ee
The last inequality is an application of the trace theorem on the cube \citep{grisvard2011elliptic}, and requires $q-\wh{q}\in L^2(\mathrm{T};H^1(\Omega))$. A small $L^2$ error in the interior alone does not control the values on the boundary. Combining \eqref{eq:boundary-discrepancy} and \eqref{eq:mismatch-trace}, we reach
\begin{equation}
 \LnormD{S_N(\na\wh{q})-\na S_N(\wh{q})}{2}{\mathrm{T}\times\T^n}^2
 \leq C_n(2N+1)\int_{\mathrm{T}}\HnormD{(q-\wh{q})(\mathbf t,\cdot)}1\Omega^2\,d\mathbf t.
 \la{eq:boundary-discrepancy-target}
\end{equation}
Thus the difference between projection and differentiation can be made small by first fixing $N$ and then making $q-\wh{q}$ small in the indicated norm. Increasing $N$ alone does not, in general, make this difference small.

In particular, combining the $L^2$ contraction with \eqref{eq:first-boundary-bound} gives
\begin{equation}
 \HnormD{S_N(f)}1{\T^n}^2
 \leq\LnormD{f}2\Omega^2+2\LnormD{\na f}2\Omega^2
      +\fr{2N+1}\pi\sum_{j=1}^n\LnormD{[f]_j}2{(-\pi,\pi)^{n-1}}^2.
 \la{eq:H1explicit}
\end{equation}
Indeed, we write $\pa_{x_j}S_N(f)=S_N(\pa_{x_j}f)-(S_N(\pa_{x_j}f)-\pa_{x_j}S_N(f))$ and apply the inequality $|a+b|^2\leq2|a|^2+2|b|^2$ to each derivative. This shows explicitly how the boundary mismatch enters the $H^1$ norm of the Fourier output.

\subsection{Successive integrations by parts}

For higher spatial derivatives, the same calculation produces the mismatches of the derivatives of $f$. We keep the notation introduced above: for example,
\begin{equation}
 [\pa_{x_j}f]_j
 =(\pa_{x_j}f)(x_j=\pi)-(\pa_{x_j}f)(x_j=-\pi).
\end{equation}
Applying \eqref{eq:one-integration} once to $f$ and then to $\pa_{x_j}f$, we obtain
\be\begin{aligned}
 (\pa_{x_j}^2f)_k
 &=ik_j(\pa_{x_j}f)_k+\fr{(-1)^{k_j}}{2\pi}([\pa_{x_j}f]_j)_{k_{\ne j}}
 \\
 &=(ik_j)^2f_k+\fr{(-1)^{k_j}}{2\pi}
       \left(ik_j([f]_j)_{k_{\ne j}}+([\pa_{x_j}f]_j)_{k_{\ne j}}\right).
 \la{eq:two-integrations}
\end{aligned}\ee
Thus, at order two, both the mismatch of $f$ and the mismatch of its first normal derivative appear. Continuing in the same way gives the following result.

\beg{prop}\la{prop:boundaryidentity}
Let $m\geq1$ be an integer and let $f\in C^m(\overline\Omega)$. Then,
\be\begin{aligned}
 &S_N(\pa_{x_j}^mf)-\pa_{x_j}^mS_N(f)
 \\
 &\quad=\fr1{2\pi}\sum_{|k|\leq N}(-1)^{k_j}
       \left(\sum_{r=0}^{m-1}(ik_j)^{m-1-r}([\pa_{x_j}^rf]_j)_{k_{\ne j}}\right)e^{ik\cdot\mathbf x}.
 \la{eq:boundaryidentity}
\end{aligned}\ee
Moreover, for $N\geq1$,
\begin{equation}
 \LnormD{S_N(\pa_{x_j}^mf)-\pa_{x_j}^mS_N(f)}2{\T^n}^2
 \leq C_m\sum_{r=0}^{m-1}N^{2m-2r-1}
                 \LnormD{[\pa_{x_j}^rf]_j}2{(-\pi,\pi)^{n-1}}^2,
 \la{eq:higher-boundary-bound}
\end{equation}
where $C_m$ depends only on $m$.
\end{prop}
\beg{proof}
\textbf{Step 1. Successive integrations by parts.}
Applying \eqref{eq:one-integration} successively to $f,\pa_{x_j}f,\ldots,\pa_{x_j}^{m-1}f$, we obtain
\begin{equation}
 (\pa_{x_j}^mf)_k
 =(ik_j)^mf_k+\fr{(-1)^{k_j}}{2\pi}
       \sum_{r=0}^{m-1}(ik_j)^{m-1-r}([\pa_{x_j}^rf]_j)_{k_{\ne j}}.
 \la{eq:repeated-boundary-coefficients}
\end{equation}
Indeed, multiplying the formula at order $m-1$ by $ik_j$ and adding the boundary term for $\pa_{x_j}^{m-1}f$ gives the formula at order $m$. Summing over $|k|\leq N$ proves \eqref{eq:boundaryidentity}. We use $(ik_j)^0=1$, including when $k_j=0$.

\textbf{Step 2. Estimating the boundary terms.}
By orthogonality and the inequality for the square of a sum of $m$ terms, we have
\be\begin{aligned}
 &\LnormD{S_N(\pa_{x_j}^mf)-\pa_{x_j}^mS_N(f)}2{\T^n}^2
 \\
 &\quad=(2\pi)^{n-2}\sum_{|k|\leq N}
       \left|\sum_{r=0}^{m-1}(ik_j)^{m-1-r}([\pa_{x_j}^rf]_j)_{k_{\ne j}}\right|^2
 \\
 &\quad\leq m(2\pi)^{n-2}\sum_{r=0}^{m-1}\sum_{|k|\leq N}
       |k_j|^{2m-2r-2}|([\pa_{x_j}^rf]_j)_{k_{\ne j}}|^2
 \\
 &\quad\leq\fr m{2\pi}\sum_{r=0}^{m-1}
       \left(\sum_{\ell=-N}^N|\ell|^{2m-2r-2}\right)
       \LnormD{[\pa_{x_j}^rf]_j}2{(-\pi,\pi)^{n-1}}^2.
 \la{eq:higher-boundary-sum}
\end{aligned}\ee
In the last line we again used Bessel's inequality in the remaining variables. For each $0\leq r\leq m-1$, we have
\begin{equation}
 \sum_{\ell=-N}^N|\ell|^{2m-2r-2}
 \leq(2N+1)N^{2m-2r-2}\leq3N^{2m-2r-1},
\end{equation}
where for exponent zero the sum is read as $2N+1$. Substituting this bound into \eqref{eq:higher-boundary-sum} proves the result, with $C_m=3m/(2\pi)$.
\end{proof}

The identities and estimates extend to $f\in H^m(\Omega)$ by smooth approximation, since derivatives of order $m$ converge in $L^2(\Omega)$ and traces of $\pa_{x_j}^rf$, $r<m$, in $L^2$ of each face.

\beg{cor}\la{cor:boundaryestimate}
Let $m\geq1$ be an integer. For every $f\in H^m(\Omega)$ and $N\geq1$,
\begin{equation}
 \HnormD{S_N(f)}m{\T^n}^2
 \leq C_{n,m}\left(\HnormD{f}m\Omega^2+
       \sum_{j=1}^n\sum_{r=0}^{m-1}N^{2m-2r-1}
             \LnormD{[\pa_{x_j}^rf]_j}2{(-\pi,\pi)^{n-1}}^2\right).
 \la{eq:boundaryestimate}
\end{equation}
Consequently, if $q\in H^\rho(\T^n)$ is periodic, $\rho\geq m$, and $\wh{q}$ is a smooth network, then
\be\begin{aligned}
 \HnormD{q-S_N(\wh{q})}m{\T^n}^2
 &\leq(1+N^2)^{m-\rho}\HnormD{q}\rho{\T^n}^2
 \\
 &\quad+C_{n,m}\left(\HnormD{q-\wh{q}}m\Omega^2+
       \sum_{j=1}^n\sum_{r=0}^{m-1}N^{2m-2r-1}
             \LnormD{[\pa_{x_j}^r\wh{q}]_j}2{(-\pi,\pi)^{n-1}}^2\right).
 \la{eq:ftnrefined}
\end{aligned}\ee
The constants are independent of $N$, $f$, $q$, and $\wh{q}$.
\end{cor}
\beg{proof}
Using the inequality
\begin{equation}
 (1+|k|^2)^m\leq(n+1)^{m-1}\left(1+\sum_{j=1}^n|k_j|^{2m}\right),
\end{equation}
we first write
\begin{equation}
 \HnormD{S_N(f)}m{\T^n}^2
 \leq(n+1)^{m-1}\left(\LnormD{S_N(f)}2{\T^n}^2+
                  \sum_{j=1}^n\LnormD{\pa_{x_j}^mS_N(f)}2{\T^n}^2\right).
\end{equation}
For each derivative term, adding and subtracting $S_N(\pa_{x_j}^mf)$ gives
\be\begin{aligned}
 \LnormD{\pa_{x_j}^mS_N(f)}2{\T^n}^2
 &\leq2\LnormD{S_N(\pa_{x_j}^mf)}2{\T^n}^2
 +2\LnormD{S_N(\pa_{x_j}^mf)-\pa_{x_j}^mS_N(f)}2{\T^n}^2
 \\
 &\leq2\LnormD{\pa_{x_j}^mf}2\Omega^2+
       2C_m\sum_{r=0}^{m-1}N^{2m-2r-1}\LnormD{[\pa_{x_j}^rf]_j}2{(-\pi,\pi)^{n-1}}^2,
\end{aligned}\ee
where we used Bessel's inequality for the first term and \eqref{eq:higher-boundary-bound} for the second. The zeroth-order term is bounded by $\LnormD{f}2\Omega^2$. Summing over $j$ proves \eqref{eq:boundaryestimate}.

To obtain the approximation estimate, we apply \eqref{eq:boundaryestimate} to $f=q-\wh{q}$. The periodicity of $q$ and its derivatives gives
\begin{equation}
 [\pa_{x_j}^r(q-\wh{q})]_j=-[\pa_{x_j}^r\wh{q}]_j,
 \qquad 0\leq r<m.
\end{equation}
The two terms in $q-S_N(\wh{q})=(q-S_N(q))+S_N(q-\wh{q})$ have disjoint Fourier modes, so
\begin{equation}
 \HnormD{q-S_N(\wh{q})}m{\T^n}^2
 =\HnormD{q-S_N(q)}m{\T^n}^2+\HnormD{S_N(q-\wh{q})}m{\T^n}^2.
 \la{eq:orthogonalerror}
\end{equation}
Combining this equality with Proposition~\ref{prop:fouriertail} and \eqref{eq:boundaryestimate} gives \eqref{eq:ftnrefined}. When $\rho=m$, the tail in \eqref{eq:orthogonalerror} still tends to zero, although its bound in \eqref{eq:ftnrefined} does not.
\end{proof}

\beg{rem}
The estimate identifies which boundary differences matter at each derivative order. In the squared $H^1$ estimate, the mismatch of the function values is multiplied by a factor of order $N$. In the squared $H^2$ estimate, the mismatch of the values is multiplied by $N^3$, while the mismatch of the first normal derivatives is multiplied by $N$. In general, the mismatch of the $r$-th normal derivative is multiplied by $N^{2m-2r-1}$.

If $f$ and its normal derivatives through order $m-1$ agree on every pair of opposite faces, all the boundary terms in \eqref{eq:boundaryestimate} vanish. The resulting $H^m$ bound is then independent of $N$. Without exact matching, the trace theorem bounds the face terms by $\HnormD{f}m\Omega^2$, giving a bound of order $N^{2m-1}$ for the squared norm, in place of the order $N^{2m}$ from \eqref{eq:besselbernstein}.
\end{rem}

\beg{rem}
The calculations above were carried out with $\mathbf t$ fixed. Since differentiation in $\mathbf t$ commutes with $S_N$, the same estimates apply to $\pa_{\mathbf t}^\alpha f$. We can therefore integrate over $\mathrm{T}$ and sum over the time derivatives. For the norm in \eqref{eq:spacetimenorm}, the spatial order is $m-|\alpha|$ for each $\alpha$; the order zero term is estimated directly by Bessel's inequality. The boundary mismatches are then those of the corresponding time derivatives, evaluated on the same spatial faces.
\end{rem}

\section{Periodic and Divergence-Free Neural Networks}
\la{sec:projection}

In this section, we introduce how to construct strictly periodic, divergence-free neural networks and we prove their ability to approximate any periodic, divergence-free vector field arbitrarily closely in all Sobolev spaces $H^m$, for any integer $m\geq0$.

For a vector field $u$, we recall the definition of the Leray--Hodge projector on $\T^n$ as
\begin{equation}
 \PP(u)=\sum_{k\in\Z^n\setminus\{0\}}
 \left(u_k-\fr{(u_k\cdot k)k}{|k|^2}\right)e^{ik\cdot\mathbf x}+\ov{u},
 \la{eq:leraydefinition}
\end{equation}
where $\ov{u}$ is the average of $u$ over $\T^n$. In the presence of nonperiodic variables, the coefficients $u_k$ and the average $\ov{u}$ depend on $\mathbf t$. We omit this dependence when no confusion can arise. The norms of vector fields are understood componentwise, with the squared $H^m$ norm equal to the sum of the squared norms of the components.

As in Proposition~\ref{prop:fouriertail}, we quantify in $N$ the approximation of a divergence-free field $u$ by the truncated Leray projector
\begin{equation}
 \PP_N(u)=\sum_{\substack{k\in\Z^n\setminus\{0\}\\|k|\leq N}}
 \left(u_k-\fr{(u_k\cdot k)k}{|k|^2}\right)e^{ik\cdot\mathbf x}+\ov{u}.
 \la{eq:truncatedleray}
\end{equation}
For an underlying function defined on $\Omega$, we take its Fourier coefficients and average over $\Omega$. The finite sum is periodic and divergence-free, since
\begin{equation}
 k\cdot\left(u_k-\fr{(u_k\cdot k)k}{|k|^2}\right)=0
 \qquad\text{for }k\ne0.
\end{equation}

\beg{prop}\la{prop:leray}
Let $N\in\N$ and let $s,m\in\R$ with $s\leq m$. Let $u\in H^m(\T^n;\R^n)$ be a periodic divergence-free vector field. Then,
\begin{equation}
 \HnormD{u-\PP_N(u)}{s}{\T^n}^2
 \leq(1+N^2)^{s-m}\HnormD{u}{m}{\T^n}^2.
 \la{eq:leraytail}
\end{equation}
Moreover, for every $u\in H^s(\T^n;\R^n)$ with $\na\cdot u=0$, the difference $u-\PP_N(u)$ tends to zero in $H^s(\T^n)$ as $N\to\infty$.
\end{prop}
\beg{proof}
Fix $N\in\N$. For $|k|>N$ and $s\leq m$, we have
\begin{equation}
 (1+|k|^2)^s\leq(1+|k|^2)^m(1+N^2)^{s-m}.
\end{equation}
Since $u$ is divergence-free, we have $u_k\cdot k=0$ and $u=\PP(u)$. Using the definition of the Sobolev norm and the above inequality, we obtain
\be\begin{aligned}
 \HnormD{u-\PP_N(u)}{s}{\T^n}^2
 &=\HnormD{\PP(u)-\PP_N(u)}{s}{\T^n}^2
 \\
 &=(2\pi)^n\sum_{|k|>N}(1+|k|^2)^s
 \left|u_k-\fr{(u_k\cdot k)k}{|k|^2}\right|^2
 \\
 &=(2\pi)^n\sum_{|k|>N}(1+|k|^2)^s|u_k|^2
 \\
 &\leq(1+N^2)^{s-m}(2\pi)^n\sum_{|k|>N}(1+|k|^2)^m|u_k|^2
 \\
 &\leq(1+N^2)^{s-m}\HnormD{u}{m}{\T^n}^2.
\end{aligned}\ee
For $u\in H^s(\T^n)$, the last sum is the tail of a convergent series.
\end{proof}

We also note that the truncated Leray projector is bounded in every periodic Sobolev space, with norm at most one. Indeed, for $v\in H^s(\T^n;\R^n)$,
\be\begin{aligned}
 \HnormD{\PP_N(v)}{s}{\T^n}^2
 &=(2\pi)^n|\ov{v}|^2
 +(2\pi)^n\sum_{0<|k|\leq N}(1+|k|^2)^s
 \left|v_k-\fr{(v_k\cdot k)k}{|k|^2}\right|^2
 \\
 &\leq(2\pi)^n\sum_{|k|\leq N}(1+|k|^2)^s|v_k|^2
 \leq\HnormD{v}{s}{\T^n}^2.
 \la{eq:leraycontraction}
\end{aligned}\ee
Here we used that subtracting the component parallel to $k$ cannot increase the length of a vector. Since $\PP_N$ commutes with derivatives in the nonperiodic variables, summing over these derivatives and integrating over $\mathrm{T}$ gives
\begin{equation}
 \HnormD{\PP_N(v)}{m}{\mathrm{T}\times\T^n}^2
 \leq\HnormD{v}{m}{\mathrm{T}\times\T^n}^2
 \la{eq:leray-spacetime}
\end{equation}
for every integer $m\geq0$. For a divergence-free $u$ in this space, the same argument as in Theorem~\ref{thm:ftn} shows that $\PP_N(u)\to u$ in $H^m(\mathrm{T}\times\T^n)$. In particular, if $u\in H^{m+r}(\mathrm{T}\times\T^n)$ for an integer $r\geq1$, then
\begin{equation}
 \HnormD{u-\PP_N(u)}{m}{\mathrm{T}\times\T^n}^2
 \leq(1+N^2)^{-r}\HnormD{u}{m+r}{\mathrm{T}\times\T^n}^2.
\end{equation}

We now prove two results on the approximation theory of periodic, divergence-free neural networks. The first builds on the standard Fourier Feature Networks of Theorem~\ref{thm:ffn}, whereas the second uses the Fourier Truncation Networks of Theorem~\ref{thm:ftn}.

\beg{thm}[$H^m$ approximation theorem for Fourier Feature Networks]\la{thm:divfree-features}
Let $\varepsilon>0$, let $m\geq0$ be an integer, and let $u\in H^m(\mathrm{T}\times\T^n;\R^n)$ be divergence-free. Then, for every $N_2\geq1$, there exist $N_1\in\N$ and a two-layer tanh neural network $\wh{U}$ such that
\begin{equation}
 \HnormD{u-\PP_{N_1}(\wh{U}\circ\widetilde\Phi_{N_2})}{m}{\mathrm{T}\times\T^n}<\varepsilon,
 \la{eq:divfreeclasses}
\end{equation}
with the property that
\begin{equation}
 \na\cdot\PP_{N_1}(\wh{U}\circ\widetilde\Phi_{N_2})=0.
\end{equation}
\end{thm}
\beg{proof}
Fix $\varepsilon>0$. We add and subtract $\PP_{N_1}(u)$ and apply Minkowski's inequality to obtain
\be\begin{aligned}
 &\HnormD{u-\PP_{N_1}(\wh{U}\circ\widetilde\Phi_{N_2})}{m}{\mathrm{T}\times\T^n}
 \\
 &\quad\leq\HnormD{u-\PP_{N_1}(u)}{m}{\mathrm{T}\times\T^n}
 +\HnormD{\PP_{N_1}(u-\wh{U}\circ\widetilde\Phi_{N_2})}{m}{\mathrm{T}\times\T^n}
 \\
 &\quad\leq\HnormD{u-\PP_{N_1}(u)}{m}{\mathrm{T}\times\T^n}
 +\HnormD{u-\wh{U}\circ\widetilde\Phi_{N_2}}{m}{\mathrm{T}\times\T^n},
\end{aligned}\ee
by \eqref{eq:leray-spacetime}. We first choose $N_1$ such that
\begin{equation}
 \HnormD{u-\PP_{N_1}(u)}{m}{\mathrm{T}\times\T^n}<\fr\varepsilon2.
\end{equation}
Then, applying Theorem~\ref{thm:ffn} to each component of $u$, with the smooth approximation described after its proof when $u$ is only in $H^m$, we obtain a neural network $\wh{U}$ such that
\begin{equation}
 \HnormD{u-\wh{U}\circ\widetilde\Phi_{N_2}}{m}{\mathrm{T}\times\T^n}<\fr\varepsilon2.
\end{equation}
The component networks can be combined into one network by concatenating their hidden layers. Combining the preceding estimates gives the desired approximation. Periodicity and the divergence-free property follow directly from the definition of $\PP_{N_1}$.
\end{proof}

\beg{rem}
The sine-only construction also gives Sobolev approximation after applying the truncated Leray projector. To see this, we first note that, for $f\in L^2(\Omega;\R^n)$ and $s\geq0$, Bessel's inequality gives
\be\begin{aligned}
 \HnormD{\PP_{N_1}(f)}{s}{\T^n}^2
 &\leq(2\pi)^n\sum_{|k|\leq N_1}(1+|k|^2)^s|f_k|^2
 \\
 &\leq(1+N_1^2)^s\LnormD{f}{2}{\Omega}^2.
 \la{eq:lerayinverse}
\end{aligned}\ee
Applying this estimate to each nonperiodic derivative of $u-\wh{U}\circ\Phi_{N_2}$, we obtain
\be\begin{aligned}
 &\HnormD{\PP_{N_1}(u-\wh{U}\circ\Phi_{N_2})}{m}{\mathrm{T}\times\T^n}^2
 \\
 &\quad\leq(1+N_1^2)^m\sum_{|\alpha|\leq m}
 \LnormD{\pa_{\mathbf t}^\alpha(u-\wh{U}\circ\Phi_{N_2})}{2}{\mathrm{T}\times\Omega}^2.
\end{aligned}\ee
For a smooth target $u$, we first choose $N_1$ as in the preceding proof, and then use Theorem~\ref{thm:sine} to make the sum smaller than $\varepsilon^2/[4(1+N_1^2)^m]$. This gives the same conclusion with $\Phi_{N_2}$ in place of $\widetilde\Phi_{N_2}$ for any fixed $N_2\geq2$. For $u\in H^m$, we first approximate $u$ by a smooth periodic, divergence-free vector field in $H^m$ and then apply the same argument to that field. Thus the obstruction of Proposition~\ref{prop:obstruction} concerns only the network before projection.
\end{rem}

Next, we show that the periodic, divergence-free construction based on Theorem~\ref{thm:ftn} has the desired approximation properties in $H^m$.

\beg{thm}[$H^m$ approximation theorem for Fourier Truncation Networks]\la{thm:divfree}
Let $\varepsilon>0$, let $m\geq0$ be an integer, and let $u\in H^m(\mathrm{T}\times\T^n;\R^n)$ be divergence-free. Then, there exist $N_1,N_2\in\N$ and a two-layer tanh neural network $\wh{u}$ such that
\begin{equation}
 \HnormD{u-\PP_{N_1}(S_{N_2}(\wh{u}))}{m}{\mathrm{T}\times\T^n}^2<\varepsilon,
 \la{eq:divfree-truncation}
\end{equation}
with the property that
\begin{equation}
 \na\cdot\PP_{N_1}(S_{N_2}(\wh{u}))=0.
\end{equation}
\end{thm}
\beg{proof}
Fix $\varepsilon>0$. We add and subtract $\PP_{N_1}(u)$ and apply Minkowski's inequality to obtain
\be\begin{aligned}
 &\HnormD{u-\PP_{N_1}(S_{N_2}(\wh{u}))}{m}{\mathrm{T}\times\T^n}^2
 \\
 &\quad\leq2\HnormD{u-\PP_{N_1}(u)}{m}{\mathrm{T}\times\T^n}^2
 +2\HnormD{\PP_{N_1}(u-S_{N_2}(\wh{u}))}{m}{\mathrm{T}\times\T^n}^2,
\end{aligned}\ee
with $N_1,N_2$ awaiting assignment. Since $u$ is divergence-free, we first choose $N_1$ sufficiently large such that
\begin{equation}
 \HnormD{u-\PP_{N_1}(u)}{m}{\mathrm{T}\times\T^n}^2<\fr\varepsilon4.
\end{equation}
Next, since $u$ and $S_{N_2}(\wh{u})$ are periodic on $\T^n$, the bound \eqref{eq:leray-spacetime} yields
\begin{equation}
 \HnormD{\PP_{N_1}(u-S_{N_2}(\wh{u}))}{m}{\mathrm{T}\times\T^n}^2
 \leq\HnormD{u-S_{N_2}(\wh{u})}{m}{\mathrm{T}\times\T^n}^2.
\end{equation}
By Theorem~\ref{thm:ftn}, applied componentwise, there exist $N_2$ and a network $\wh{u}$ such that
\begin{equation}
 \HnormD{u-S_{N_2}(\wh{u})}{m}{\mathrm{T}\times\T^n}^2<\fr\varepsilon4.
\end{equation}
Therefore, we deduce that
\begin{equation}
 \HnormD{u-\PP_{N_1}(S_{N_2}(\wh{u}))}{m}{\mathrm{T}\times\T^n}^2
 <2\fr\varepsilon4+2\fr\varepsilon4=\varepsilon.
\end{equation}
The output is periodic and divergence-free by the definition of $\PP_{N_1}$.
\end{proof}

\beg{rem}\la{rem:meanfree}
The truncated Leray projector preserves the spatial mean. If the target $u$ has zero spatial mean, we take the mean-free version of either approximating network,
\begin{equation}
 \wh{u}_0(\mathbf t,\mathbf x)=\wh{u}(\mathbf t,\mathbf x)-\ov{\wh{u}}(\mathbf t),
 \qquad
 \ov{\wh{u}}(\mathbf t)=\fr1{(2\pi)^n}\int_{\T^n}\wh{u}(\mathbf t,\mathbf x)\,d\mathbf x,
\end{equation}
where $\wh{u}$ here denotes the projected output. Removing the zero Fourier mode does not increase the $H^m(\mathrm{T}\times\T^n)$ error and leaves periodicity and the divergence-free property unchanged. In particular, Poincar\'e's inequality gives
\begin{equation}
 \LnormD{\wh{u}_0}{2}{\T^n}^2\leq\LnormD{\na\wh{u}_0}{2}{\T^n}^2.
\end{equation}
These constructions also allow us to integrate by parts without boundary terms and to apply the periodic nonlocal operators. We will use these properties in the following sections.
\end{rem}

\section{Application to the Navier--Stokes Equation}
\la{sec:NS}

We consider the Navier--Stokes system
\begin{equation}
 \begin{cases}
 \pa_tu+u\cdot\na u-\nu\Delta u+\na p=0,\\
 \na\cdot u=0,
 \end{cases}
 \la{eq:NS}
\end{equation}
on $\T^2$ with periodic boundary conditions, viscosity $\nu>0$, and smooth, divergence-free initial data $u_0(x)=u(0,x)$. In two dimensions, the corresponding solution exists globally in time and remains smooth, with $u\in C^\infty([0,T]\times\T^2)$ for every $T>0$ \citep{constantin1988}. The pressure is determined up to a function of time. We choose a smooth representative; its spatially constant part does not affect the equation or the residual below.

We are now interested in approximating the solution using the Fourier Feature Network and Fourier Truncation Network methods proposed above. Since both methods provide approximation in $H^s$, we first establish the generalization and total error estimates in these spaces. We use a periodic, divergence-free velocity network $\wh{u}$ and a separate periodic scalar pressure network $\wh{p}$. No condition on their spatial means is needed for these estimates.

We define the PDE residual and the initial residual by
\begin{equation}
 \mathcal R_{\mathrm{PDE}}:=\pa_t\wh{u}+\wh{u}\cdot\na\wh{u}-\nu\Delta\wh{u}+\na\wh{p},
 \qquad
 \mathcal R_i:=(u-\wh{u})(0,\cdot).
 \la{eq:NSresidual}
\end{equation}
Subtracting the residual equation from \eqref{eq:NS}, and adding and subtracting $\wh{u}\cdot\na u$, yields
\be\begin{aligned}
 &\pa_t(u-\wh{u})+((u-\wh{u})\cdot\na)u
 +\wh{u}\cdot\na(u-\wh{u})
 \\
 &\qquad-\nu\Delta(u-\wh{u})+\na(p-\wh{p})=-\mathcal R_{\mathrm{PDE}}.
 \la{eq:NSdifference}
\end{aligned}\ee
All norms without a specified domain in the spatial estimates below are taken over $\T^2$.

\subsection{Generalization and total error estimates in $H^s$}

For an integer $s\geq0$, we define the generalization error
\be\begin{aligned}
 \mathcal E_G^2[s]
 &:=(\mathcal E_G^{\mathrm{PDE}}[s])^2+(\mathcal E_G^i[s])^2
 \\
 &:=\int_0^T\HnormD{\mathcal R_{\mathrm{PDE}}}{s}{\T^2}^2\,dt
 +\HnormD{(u-\wh{u})(0,\cdot)}{s}{\T^2}^2,
 \la{eq:NSstrongloss}
\end{aligned}\ee
and the total error
\begin{equation}
 \mathcal E^2[s]:=\int_0^T\HnormD{u-\wh{u}}{s}{\T^2}^2\,dt.
 \la{eq:NStotal}
\end{equation}

\beg{thm}[Generalization error estimate]\la{thm:NSgeneralization}
Let $s\geq0$ be an integer and let $T>0$. For every $\varepsilon>0$, there exist a periodic, divergence-free velocity network $\wh{u}$ and a periodic pressure network $\wh{p}$ such that
\begin{equation}
 \mathcal E_G^2[s]<\varepsilon.
\end{equation}
The velocity network can be chosen from either construction in Theorems~\ref{thm:divfree-features} and~\ref{thm:divfree}.
\end{thm}
\beg{proof}
\textbf{Step 1. Estimation of $\mathcal E_G^i[s]$.}
By the trace inequality in time, we have
\begin{equation}
 \HnormD{(u-\wh{u})(0,\cdot)}{s}{\T^2}^2
 \leq C_{s,T}\HnormD{u-\wh{u}}{s+1}{[0,T]\times\T^2}^2.
\end{equation}

\textbf{Step 2. Estimation of $\mathcal E_G^{\mathrm{PDE}}[s]$.}
Subtracting the equation for $u$, and using the triangle inequality, gives
\be\begin{aligned}
 &\int_0^T\HnormD{\mathcal R_{\mathrm{PDE}}}{s}{\T^2}^2\,dt
 \\
 &\quad\leq C\left(\HnormD{u-\wh{u}}{s+1}{[0,T]\times\T^2}^2
 +\nu^2\HnormD{u-\wh{u}}{s+2}{[0,T]\times\T^2}^2
 +\HnormD{p-\wh{p}}{s+1}{[0,T]\times\T^2}^2\right)
 \\
 &\qquad+C\int_0^T\HnormD{u\cdot\na u-\wh{u}\cdot\na\wh{u}}{s}{\T^2}^2\,dt.
\end{aligned}\ee
For the nonlinear term, we add and subtract $\wh{u}\cdot\na u$ and apply the Kato--Ponce product inequality \citep{kato1988,benyi2025}, obtaining
\be\begin{aligned}
 &\Hnorm{u\cdot\na u-\wh{u}\cdot\na\wh{u}}{s}^2
 \\
 &\quad\leq C\Hnorm{((u-\wh{u})\cdot\na)u}{s}^2
 +C\Hnorm{(\wh{u}\cdot\na)(u-\wh{u})}{s}^2
 \\
 &\quad\leq C\left(\Hnorm{u-\wh{u}}{s}^2\Lnorm{\na u}{\infty}^2
 +\Lnorm{u-\wh{u}}{\infty}^2\Hnorm{\na u}{s}^2\right)
 \\
 &\qquad+C\left(\Hnorm{\wh{u}}{s}^2\Lnorm{\na(u-\wh{u})}{\infty}^2
 +\Lnorm{\wh{u}}{\infty}^2\Hnorm{\na(u-\wh{u})}{s}^2\right).
\end{aligned}\ee
The case $s=0$ follows directly from H\"older's inequality. Integrating in time, using Sobolev embedding on $[0,T]\times\T^2$, and applying the triangle inequality to $\wh{u}$, we reach
\be\begin{aligned}
 &\int_0^T\Hnorm{u\cdot\na u-\wh{u}\cdot\na\wh{u}}{s}^2\,dt
 \\
 &\quad\leq C\left(\HnormD{u}{s+3}{[0,T]\times\T^2}^2
 +\HnormD{\wh{u}}{s+3}{[0,T]\times\T^2}^2\right)
 \HnormD{u-\wh{u}}{s+3}{[0,T]\times\T^2}^2
 \\
 &\quad\leq C\HnormD{u}{s+3}{[0,T]\times\T^2}^2
 \HnormD{u-\wh{u}}{s+3}{[0,T]\times\T^2}^2
 +C\HnormD{u-\wh{u}}{s+3}{[0,T]\times\T^2}^4.
\end{aligned}\ee
Here the spatial $L^\infty$ factors are bounded uniformly in time by the displayed space--time Sobolev norms. We retain the full Sobolev norms, since the undifferentiated velocity difference need not have zero mean.

\textbf{Step 3. Conclusion.}
Combining the preceding estimates, we obtain
\be\begin{aligned}
 \mathcal E_G^2[s]
 &\leq C\left(1+\HnormD{u}{s+3}{[0,T]\times\T^2}^2\right)
            \HnormD{u-\wh{u}}{s+3}{[0,T]\times\T^2}^2
 \\
 &\quad+C\HnormD{u-\wh{u}}{s+3}{[0,T]\times\T^2}^4
 +C\HnormD{p-\wh{p}}{s+1}{[0,T]\times\T^2}^2,
\end{aligned}\ee
where $C$ depends on $s$, $T$, $\nu$, and the domain. The approximation theorems make each difference on the right arbitrarily small, which proves the result.
\end{proof}

\beg{thm}[Total error estimates]\la{thm:NShigher}
Let $T>0$ and define
\begin{equation}
 B_{T,0}:=\exp\left(T+2\int_0^T\Lnorm{\na u}{\infty}\,dt\right)\mathcal E_G^2[0],
 \la{eq:NSB0}
\end{equation}
\be\begin{aligned}
 B_{T,1}&:=\exp\left(T+2\int_0^T\Lnorm{\na u}{\infty}\,dt\right)\\
 &\qquad\times\left(\mathcal E_G^2[1]+\fr{B_{T,0}}\nu\int_0^T\Lnorm{\na u}{\infty}^2\,dt\right).
 \la{eq:NSB1}
\end{aligned}\ee
Then, for $0\leq t\leq T$,
\begin{equation}
 \Lnorm{(u-\wh{u})(t)}{2}^2
 +2\nu\int_0^t\Lnorm{\na(u-\wh{u})}{2}^2\,d\tau\leq B_{T,0},
 \la{eq:NSstrong0}
\end{equation}
\begin{equation}
 \Lnorm{\na(u-\wh{u})(t)}{2}^2
 +\nu\int_0^t\Lnorm{\Delta(u-\wh{u})}{2}^2\,d\tau\leq B_{T,1}.
 \la{eq:NSstrong1}
\end{equation}
For every integer $s\geq2$, there is a constant $C_{s,\nu}$, depending only on $s$ and $\nu$, such that
\be\begin{aligned}
 &\Hnorm{(u-\wh{u})(t)}{s}^2
 +\nu\int_0^t\Lnorm{\Lambda^{s+1}(u-\wh{u})}{2}^2\,d\tau
 \\
 &\quad\leq C_s\exp\left(C_{s,\nu}\left[T+\int_0^T\Hnorm{u}{s+2}\,d\tau
 +\fr{B_{T,1}}\nu\right]\right)\mathcal E_G^2[s].
 \la{eq:NSstrongs}
\end{aligned}\ee
Consequently, $\mathcal E^2[0]\leq TB_{T,0}$, $\mathcal E^2[1]\leq T(B_{T,0}+B_{T,1})$, and $\mathcal E^2[s]$ is bounded by $T$ times the right-hand side of \eqref{eq:NSstrongs} for $s\geq2$.
\end{thm}
\beg{proof}
\textbf{Step 1. $L^2$ total error estimate.}
We multiply \eqref{eq:NSdifference} by $u-\wh{u}$ and integrate over $\T^2$. By periodicity, the diffusion term integrates by parts without boundary terms, giving
\be\begin{aligned}
 &\fr12\fr{d}{dt}\Lnorm{u-\wh{u}}{2}^2+\nu\Lnorm{\na(u-\wh{u})}{2}^2
 \\
 &\quad=-\int_{\T^2}((u-\wh{u})\cdot\na)u\cdot(u-\wh{u})\,dx
 -\int_{\T^2}(\wh{u}\cdot\na)(u-\wh{u})\cdot(u-\wh{u})\,dx
 \\
 &\qquad-\int_{\T^2}\na(p-\wh{p})\cdot(u-\wh{u})\,dx
 -\int_{\T^2}\mathcal R_{\mathrm{PDE}}\cdot(u-\wh{u})\,dx.
\end{aligned}\ee
Two terms vanish by the divergence-free property. Indeed,
\begin{equation}
 \int_{\T^2}(\wh{u}\cdot\na)(u-\wh{u})\cdot(u-\wh{u})\,dx
 =-\fr12\int_{\T^2}(\na\cdot\wh{u})|u-\wh{u}|^2\,dx=0,
\end{equation}
and
\begin{equation}
 \int_{\T^2}\na(p-\wh{p})\cdot(u-\wh{u})\,dx
 =-\int_{\T^2}(p-\wh{p})\na\cdot(u-\wh{u})\,dx=0.
\end{equation}
H\"older's and Young's inequalities applied to the remaining terms give
\be\begin{aligned}
 &\fr{d}{dt}\Lnorm{u-\wh{u}}{2}^2+2\nu\Lnorm{\na(u-\wh{u})}{2}^2
 \\
 &\quad\leq\left(1+2\Lnorm{\na u}{\infty}\right)\Lnorm{u-\wh{u}}{2}^2
 +\Lnorm{\mathcal R_{\mathrm{PDE}}}{2}^2.
\end{aligned}\ee
Multiplying by $\exp(-t-2\int_0^t\Lnorm{\na u}{\infty}\,d\tau)$ and integrating in time proves \eqref{eq:NSstrong0}.

\textbf{Step 2. $H^1$ total error estimate.}
We first recall the two-dimensional cancellation
\begin{equation}
 \int_{\T^2}(f\cdot\na f)\cdot\Delta f\,dx=0
 \la{eq:NS2Dcancellation}
\end{equation}
for a smooth periodic divergence-free vector field $f$. It follows from the identity
\begin{equation}
 \operatorname{Trace}(M^\top M^2)=0,
\end{equation}
which holds for any $2\times2$ traceless matrix $M$, since $M^2$ is a multiple of the identity matrix. With $M_{ij}=\pa_{x_j}f_i$, integration by parts and $\na\cdot f=0$ give
\be\begin{aligned}
 \int_{\T^2}(f\cdot\na f)\cdot\Delta f\,dx
 &=-\sum_{i,j,k=1}^2\int_{\T^2}
 (\pa_{x_k}f_j)(\pa_{x_j}f_i)(\pa_{x_k}f_i)\,dx
 \\
 &=-\int_{\T^2}\operatorname{Trace}(M^\top M^2)\,dx=0.
\end{aligned}\ee
In our case, $f=u-\wh{u}$ is divergence-free thanks to the network construction.
We now multiply \eqref{eq:NSdifference} by $-\Delta(u-\wh{u})$ and integrate. The pressure term again vanishes. Writing $\wh{u}=u-(u-\wh{u})$ in the second transport term, we apply \eqref{eq:NS2Dcancellation} to $u-\wh{u}$. The remaining terms are estimated as follows:
\be\begin{aligned}
 \left|\int_{\T^2}(u\cdot\na)(u-\wh{u})\cdot\Delta(u-\wh{u})\,dx\right|
 &\leq\Lnorm{\na u}{\infty}\Lnorm{\na(u-\wh{u})}{2}^2,
 \\
 \left|\int_{\T^2}((u-\wh{u})\cdot\na)u\cdot\Delta(u-\wh{u})\,dx\right|
 &\leq\fr\nu2\Lnorm{\Delta(u-\wh{u})}{2}^2
 \\
 &\quad+\fr1{2\nu}\Lnorm{u-\wh{u}}{2}^2\Lnorm{\na u}{\infty}^2.
\end{aligned}\ee
The first inequality follows by integration by parts; the term containing $u\cdot\na\pa_j(u-\wh{u})$ integrates to zero. For the residual term, we have
\begin{equation}
 \left|\int_{\T^2}\mathcal R_{\mathrm{PDE}}\cdot\Delta(u-\wh{u})\,dx\right|
 \leq\fr12\Lnorm{\na\mathcal R_{\mathrm{PDE}}}{2}^2
 +\fr12\Lnorm{\na(u-\wh{u})}{2}^2.
\end{equation}
Combining these estimates, we obtain
\be\begin{aligned}
 &\fr{d}{dt}\Lnorm{\na(u-\wh{u})}{2}^2+\nu\Lnorm{\Delta(u-\wh{u})}{2}^2
 \\
 &\quad\leq\left(1+2\Lnorm{\na u}{\infty}\right)\Lnorm{\na(u-\wh{u})}{2}^2
 +\Lnorm{\na\mathcal R_{\mathrm{PDE}}}{2}^2
 +\fr1\nu\Lnorm{u-\wh{u}}{2}^2\Lnorm{\na u}{\infty}^2.
\end{aligned}\ee
Using \eqref{eq:NSstrong0} and the same integrating factor as in Step 1 proves \eqref{eq:NSstrong1}. In particular,
\begin{equation}
 \int_0^T\Lnorm{\Delta(u-\wh{u})}{2}^2\,dt\leq\fr{B_{T,1}}\nu.
 \la{eq:NSsecondderivative}
\end{equation}

\textbf{Step 3. $H^s$ total error estimate.}
Let $s\geq2$. We apply $\Lambda^s$ to the difference equation and multiply by $\Lambda^s(u-\wh{u})$. Adding and subtracting the transport terms gives
\begin{equation}
 u\cdot\na u-\wh{u}\cdot\na\wh{u}
 =((u-\wh{u})\cdot\na)u
 -((u-\wh{u})\cdot\na)(u-\wh{u})+u\cdot\na(u-\wh{u}).
 \la{eq:NSnonlineardifference}
\end{equation}
The pressure term vanishes, since
\begin{equation}
 \int_{\T^2}\na(p-\wh{p})\cdot\Lambda^{2s}(u-\wh{u})\,dx
 =-\int_{\T^2}(p-\wh{p})\Lambda^{2s}\na\cdot(u-\wh{u})\,dx=0.
\end{equation}
Therefore,
\be\begin{aligned}
 &\fr12\fr{d}{dt}\Lnorm{\Lambda^s(u-\wh{u})}{2}^2
 +\nu\Lnorm{\Lambda^{s+1}(u-\wh{u})}{2}^2
 \\
 &\quad=-\int_{\T^2}\Lambda^s\big(((u-\wh{u})\cdot\na)u\big)\cdot\Lambda^s(u-\wh{u})\,dx
 \\
 &\qquad+\int_{\T^2}\Lambda^s\big(((u-\wh{u})\cdot\na)(u-\wh{u})\big)\cdot\Lambda^s(u-\wh{u})\,dx
 \\
 &\qquad-\int_{\T^2}\Lambda^s\big((u\cdot\na)(u-\wh{u})\big)\cdot\Lambda^s(u-\wh{u})\,dx
 \\
 &\qquad-\int_{\T^2}\Lambda^s\mathcal R_{\mathrm{PDE}}\cdot\Lambda^s(u-\wh{u})\,dx
 \\
 &\quad=:I+II+III+IV.
 \la{eq:NShigheridentity}
\end{aligned}\ee
For the first term, the Kato--Ponce inequality and Sobolev embedding give
\be\begin{aligned}
 |I|&=\left|\int_{\T^2}\Lambda^s\big(((u-\wh{u})\cdot\na)u\big)
                   \cdot\Lambda^s(u-\wh{u})\,dx\right|
 \\
 &\leq C_s\Lnorm{\Lambda^s(u-\wh{u})}{2}
 \left(\Lnorm{\Lambda^s(u-\wh{u})}{2}\Lnorm{\na u}{\infty}
 +\Lnorm{u-\wh{u}}{\infty}\Lnorm{\Lambda^s\na u}{2}\right)
 \\
 &\leq C_s\Hnorm{u}{s+1}\Hnorm{u-\wh{u}}{s}^2
 \\
 &\leq C_s\Hnorm{u}{s+1}
 \left(\Lnorm{u-\wh{u}}{2}^2+\Lnorm{\Lambda^s(u-\wh{u})}{2}^2\right).
 \la{eq:NSlinearhigher}
\end{aligned}\ee
The $L^2$ term is needed because $u-\wh{u}$ need not be mean-free; we use
\begin{equation}
 \Lnorm{u-\wh{u}}{\infty}\leq C_s\Hnorm{u-\wh{u}}{s}
 \leq C_s\left(\Lnorm{u-\wh{u}}{2}+\Lnorm{\Lambda^s(u-\wh{u})}{2}\right).
\end{equation}
For the second term, we subtract the vanishing transport integral
\begin{equation}
 \int_{\T^2}\big((u-\wh{u})\cdot\na\Lambda^s(u-\wh{u})\big)
                    \cdot\Lambda^s(u-\wh{u})\,dx=0.
\end{equation}
Applying the Kato--Ponce commutator estimate, the Ladyzhenskaya inequality, Poincar\'e's inequality, and then Young's inequality, we obtain
\be\begin{aligned}
 |II|&=\left|\int_{\T^2}\left[
 \Lambda^s\big(((u-\wh{u})\cdot\na)(u-\wh{u})\big)
 -(u-\wh{u})\cdot\na\Lambda^s(u-\wh{u})\right]
 \cdot\Lambda^s(u-\wh{u})\,dx\right|
 \\
 &\leq C_s\Lnorm{\Lambda^s(u-\wh{u})}{2}
 \Lnorm{\Lambda^s(u-\wh{u})}{4}\Lnorm{\na(u-\wh{u})}{4}
 \\
 &\leq C_s\Lnorm{\Lambda^s(u-\wh{u})}{2}^{3/2}
 \Lnorm{\Lambda^{s+1}(u-\wh{u})}{2}^{1/2}
 \Lnorm{\na(u-\wh{u})}{2}^{1/2}\Lnorm{\Delta(u-\wh{u})}{2}^{1/2}
 \\
 &\leq C_s\Lnorm{\Lambda^s(u-\wh{u})}{2}^{3/2}
 \Lnorm{\Lambda^{s+1}(u-\wh{u})}{2}^{1/2}\Lnorm{\Delta(u-\wh{u})}{2}
 \\
 &\leq\fr\nu2\Lnorm{\Lambda^{s+1}(u-\wh{u})}{2}^2
 +C_s\nu^{-1/3}\Lnorm{\Delta(u-\wh{u})}{2}^{4/3}\Lnorm{\Lambda^s(u-\wh{u})}{2}^2
 \\
 &\leq\fr\nu2\Lnorm{\Lambda^{s+1}(u-\wh{u})}{2}^2
 +C_{s,\nu}\left(1+\Lnorm{\Delta(u-\wh{u})}{2}^2\right)
 \Lnorm{\Lambda^s(u-\wh{u})}{2}^2.
\end{aligned}\ee
These derivative estimates do not require $u-\wh{u}$ to have zero mean. Indeed, positive derivatives have zero mean, and
\begin{equation}
 \Lnorm{\Lambda^m f}{2}\leq\Lnorm{\Lambda^n f}{2},
 \qquad 1\leq m\leq n.
\end{equation}
Also, the spatially constant part of $u-\wh{u}$ commutes with $\Lambda^s$ in the transport commutator and therefore contributes nothing to $II$.

Similarly, subtracting the vanishing integral of $u\cdot\na\Lambda^s(u-\wh{u})$ against $\Lambda^s(u-\wh{u})$, we estimate the third term by
\be\begin{aligned}
 |III|&=\left|\int_{\T^2}\left[
 \Lambda^s\big((u\cdot\na)(u-\wh{u})\big)
 -u\cdot\na\Lambda^s(u-\wh{u})\right]
 \cdot\Lambda^s(u-\wh{u})\,dx\right|
 \\
 &\leq C_s\Lnorm{\Lambda^s(u-\wh{u})}{2}
 \left(\Lnorm{\na(u-\wh{u})}{4}\Lnorm{\Lambda^s u}{4}
 +\Lnorm{\Lambda^s(u-\wh{u})}{2}\Lnorm{\na u}{\infty}\right)
 \\
 &\leq C_s\Lnorm{\Lambda^s(u-\wh{u})}{2}
 \left(\Lnorm{\Delta(u-\wh{u})}{2}\Lnorm{\Lambda^{s+1}u}{2}
 +\Lnorm{\Lambda^s(u-\wh{u})}{2}\Lnorm{\na u}{\infty}\right)
 \\
 &\leq C_s\Hnorm{u}{s+2}\Lnorm{\Lambda^s(u-\wh{u})}{2}^2.
\end{aligned}\ee
Finally, H\"older's and Young's inequalities give
\be\begin{aligned}
 |IV|&=\left|\int_{\T^2}\Lambda^s\mathcal R_{\mathrm{PDE}}\cdot\Lambda^s(u-\wh{u})\,dx\right|
 \\
 &\leq\fr12\Lnorm{\Lambda^s\mathcal R_{\mathrm{PDE}}}{2}^2
 +\fr12\Lnorm{\Lambda^s(u-\wh{u})}{2}^2.
\end{aligned}\ee
Combining the preceding estimates and adding the $L^2$ inequality from Step 1 to retain control of the mean, we obtain
\be\begin{aligned}
 &\fr{d}{dt}\left(\Lnorm{u-\wh{u}}{2}^2+\Lnorm{\Lambda^s(u-\wh{u})}{2}^2\right)
 +\nu\Lnorm{\Lambda^{s+1}(u-\wh{u})}{2}^2
 \\
 &\quad\leq C_{s,\nu}\left(1+\Hnorm{u}{s+2}+\Lnorm{\Delta(u-\wh{u})}{2}^2\right)
 \left(\Lnorm{u-\wh{u}}{2}^2+\Lnorm{\Lambda^s(u-\wh{u})}{2}^2\right)
 \\
 &\qquad+C_s\Hnorm{\mathcal R_{\mathrm{PDE}}}{s}^2.
\end{aligned}\ee
For $s\geq1$, the Fourier weights satisfy
\begin{equation}
 1+|k|^{2s}\leq(1+|k|^2)^s\leq2^{s-1}(1+|k|^{2s}).
\end{equation}
Gronwall's inequality, together with \eqref{eq:NSsecondderivative} and this norm equivalence, proves \eqref{eq:NSstrongs}. Integrating the estimates in time proves the corresponding bounds for $\mathcal E^2[s]$.
\end{proof}

\beg{rem}
For $s\geq1$, the Sobolev weights give $\mathcal E_G[0]\leq\mathcal E_G[1]\leq\mathcal E_G[s]$. Consequently, $B_{T,0}$ and $B_{T,1}$ tend to zero with the generalization error. The $L^2$ term retained in the higher-order proof also controls the spatial mean, so these estimates require no mean-free assumption on $u$ or $\wh{u}$.
\end{rem}

\beg{rem}
The Leray--Hodge projector is the $L^2$ orthogonal projection onto divergence-free vector fields. Applying it to \eqref{eq:NSresidual} gives
\begin{equation}
 \PP(\mathcal R_{\mathrm{PDE}})
 =\pa_t\wh{u}+\PP(\wh{u}\cdot\na\wh{u})-\nu\Delta\wh{u}.
\end{equation}
The same velocity estimates hold with this projected residual in place of $\mathcal R_{\mathrm{PDE}}$, since all the functions against which the residual is integrated are divergence-free. In this formulation, no pressure approximation is required. If $\wh{u}$ contains only frequencies $|k|\leq M$, its nonlinear term may contain frequencies up to $2M$. Thus $\PP_{2M}$ suffices to evaluate the full projected residual. Using only $\PP_M$ omits
\begin{equation}
 (\PP-\PP_M)(\wh{u}\cdot\na\wh{u}),
 \la{eq:NSomitted}
\end{equation}
which must be retained as an additional error term when applying the estimates.
\end{rem}

\subsection{An energy estimate with an $H^{-1}$ residual}
\la{subsec:NSenergy}

Assume in this subsection that $u_0$ has zero spatial mean, so that $u$ remains mean-free, choose the zero-mean normalization for $p$, and set
\begin{equation}
 \wh{U}:=\wh{u}-\ov{\wh{u}},\qquad
 \wh{P}:=\wh{p}-\ov{\wh{p}}.
 \la{eq:NSmeanfree}
\end{equation}
We use $\mathcal R_{\mathrm{PDE}}$ for the residual \eqref{eq:NSresidual} evaluated at $\wh{U},\wh{P}$. It has zero mean, so $\Lambda^{-1}\mathcal R_{\mathrm{PDE}}$ is well defined, and the difference equation \eqref{eq:NSdifference} holds with $\wh{U},\wh{P}$ in place of $\wh{u},\wh{p}$. The next estimate controls the velocity error by the $\dot H^{-1}$ norm of the residual.

\beg{thm}[Energy estimate with an $H^{-1}$ residual]\la{thm:NSenergy}
Define
\begin{equation}
 \mathcal E_{G,\mathrm{energy}}^2
 :=\Lnorm{(u-\wh{U})(0)}{2}^2
 +\fr1\nu\LnormD{\Lambda^{-1}\mathcal R_{\mathrm{PDE}}}{2}{[0,T]\times\T^2}^2.
\end{equation}
Then, for $0\leq t\leq T$,
\be\begin{aligned}
 &\Lnorm{(u-\wh{U})(t)}{2}^2
 +\nu\int_0^t\Lnorm{\na(u-\wh{U})}{2}^2\,d\tau
 \\
 &\quad\leq\exp\left(2\int_0^t\Lnorm{\na u}{\infty}\,d\tau\right)
 \mathcal E_{G,\mathrm{energy}}^2.
 \la{eq:NSenergy}
\end{aligned}\ee
\end{thm}
\beg{proof}
We repeat Step 1 of the proof of Theorem~\ref{thm:NShigher}, with the mean-free networks $\wh{U},\wh{P}$, estimating the residual term instead by
\be\begin{aligned}
 \left|\int_{\T^2}\mathcal R_{\mathrm{PDE}}\cdot(u-\wh{U})\,dx\right|
 &\leq\Lnorm{\Lambda^{-1}\mathcal R_{\mathrm{PDE}}}{2}\Lnorm{\na(u-\wh{U})}{2}
 \\
 &\leq\fr1{2\nu}\Lnorm{\Lambda^{-1}\mathcal R_{\mathrm{PDE}}}{2}^2
 +\fr\nu2\Lnorm{\na(u-\wh{U})}{2}^2.
\end{aligned}\ee
Absorbing the last term into the diffusion gives
\be\begin{aligned}
 &\fr{d}{dt}\Lnorm{u-\wh{U}}{2}^2+\nu\Lnorm{\na(u-\wh{U})}{2}^2
 \\
 &\quad\leq2\Lnorm{\na u}{\infty}\Lnorm{u-\wh{U}}{2}^2
 +\fr1\nu\Lnorm{\Lambda^{-1}\mathcal R_{\mathrm{PDE}}}{2}^2.
\end{aligned}\ee
Multiplying by the integrating factor $\exp(-2\int_0^t\Lnorm{\na u}{\infty}\,d\tau)$ and integrating proves the result. Since $\Lnorm{\Lambda^{-1}\mathcal R_{\mathrm{PDE}}}{2}\leq\Lnorm{\mathcal R_{\mathrm{PDE}}}{2}$, the proof of Theorem~\ref{thm:NSgeneralization}, using the mean-free approximations of Remark~\ref{rem:meanfree}, also makes this generalization error arbitrarily small.
\end{proof}

\section{Application to the Fractional Advection--Diffusion Equation}
\la{sec:fractional}

In this section, we consider the nonlocal advection--diffusion process described by
\begin{equation}
 \pa_t\theta+u\cdot\na\theta+\Lambda^\alpha\theta=0,
 \qquad 0<\alpha<2,
 \la{eq:AD}
\end{equation}
on $\T^d$ with periodic boundary conditions. We assume that $u\in C^\infty([0,T]\times\T^d;\R^d)$ is a prescribed divergence-free vector field and that $\theta_0(x)=\theta(0,x)\in C^\infty(\T^d)$. Under these assumptions, the equation admits a unique smooth solution on every finite time interval. The spatial mean of $\theta$ is conserved, since the transport term is a divergence and $\Lambda^\alpha$ vanishes on constants. The estimates below need no assumption on this mean.

For $f:\T^d\to\R$, we define the truncated fractional Laplacian of order $\alpha$ by
\begin{equation}
 \Lambda_N^\alpha f(x):=\sum_{|k|\leq N}|k|^\alpha f_ke^{ik\cdot x},
 \qquad
 f_k=\fr1{(2\pi)^d}\int_{\T^d}f(x)e^{-ik\cdot x}\,dx.
 \la{eq:ADtruncatedoperator}
\end{equation}
Let $\wh{\theta}$ be a periodic scalar network obtained from the sine--cosine Fourier Feature construction or the Fourier Truncation construction. For $N\in\N$, we define the PDE residual by
\begin{equation}
 \mathcal R_{\mathrm{PDE}}:=\pa_t\wh{\theta}+u\cdot\na\wh{\theta}+\Lambda_N^\alpha\wh{\theta},
 \la{eq:ADresidual}
\end{equation}
the generalization error by
\be\begin{aligned}
 \mathcal E_G^2[s]
 &:=(\mathcal E_G^{\mathrm{PDE}}[s])^2+(\mathcal E_G^i[s])^2
 \\
 &:=\int_0^T\Hnorm{\mathcal R_{\mathrm{PDE}}}{s}^2\,dt
 +\Hnorm{(\theta-\wh{\theta})(0,\cdot)}{s}^2,
 \la{eq:ADloss}
\end{aligned}\ee
and the total error by
\begin{equation}
 \mathcal E^2[s]:=\int_0^T\Hnorm{\theta-\wh{\theta}}{s}^2\,dt,
 \qquad s\geq0.
 \la{eq:ADtotal}
\end{equation}
All spatial norms without a specified domain are taken over $\T^d$. The dependence of $\mathcal E_G[s]$ on $N$ is understood. Both periodic constructions admit approximation in these norms, so the estimates below apply to either method.

Before proceeding with the error estimates, we provide a quantitative rate for the convergence of $\Lambda_N^\alpha$ to $\Lambda^\alpha$ in $H^s$.

\beg{prop}\la{prop:ADoperatortail}
Let $N\in\N$, $0<\alpha<2$, and $s,m\in\R$ with $s+\alpha\leq m$. For every $f\in H^m(\T^d)$,
\begin{equation}
 \HnormD{\Lambda^\alpha f-\Lambda_N^\alpha f}{s}{\T^d}^2
 \leq(1+N^2)^{s+\alpha-m}\HnormD{f}{m}{\T^d}^2.
 \la{eq:ADoperatortail}
\end{equation}
\end{prop}
\beg{proof}
By the definition of the $H^s$ norm, we have
\be\begin{aligned}
 \HnormD{\Lambda^\alpha f-\Lambda_N^\alpha f}{s}{\T^d}^2
 &=(2\pi)^d\sum_{|k|>N}(1+|k|^2)^s|k|^{2\alpha}|f_k|^2
 \\
 &\leq(2\pi)^d\sum_{|k|>N}(1+|k|^2)^{s+\alpha}|f_k|^2
 \\
 &\leq(1+N^2)^{s+\alpha-m}(2\pi)^d\sum_{|k|>N}(1+|k|^2)^m|f_k|^2
 \\
 &\leq(1+N^2)^{s+\alpha-m}\HnormD{f}{m}{\T^d}^2.
\end{aligned}\ee
\end{proof}

\subsection{Generalization and total error estimates in $H^s$}
\la{sec:truncated}

\beg{thm}[Generalization error estimate]\la{thm:ADgeneralization}
Let $s\geq0$, $m>s+\alpha$, and $T>0$. For every $\varepsilon>0$, there exist $N\in\N$ and a periodic network $\wh{\theta}$ from either construction such that
\begin{equation}
 \mathcal E_G^2[s]
 +(1+N^2)^{s+\alpha-m}\int_0^T\Hnorm{\theta}{m}^2\,dt<\varepsilon.
\end{equation}
\end{thm}
\beg{proof}
Fix $\varepsilon>0$ and choose an integer $r>s+2$.

\textbf{Step 1. Estimation of $\mathcal E_G^i[s]$.}
By the trace inequality in time, the initial residual can be bounded by
\be\begin{aligned}
 \Hnorm{(\theta-\wh{\theta})(0,\cdot)}{s}^2
 &\leq C_T\int_0^T\left(\Hnorm{\theta-\wh{\theta}}{s}^2
 +\Hnorm{\pa_t(\theta-\wh{\theta})}{s}^2\right)\,dt
 \\
 &\leq C_T\HnormD{\theta-\wh{\theta}}{r}{[0,T]\times\T^d}^2.
\end{aligned}\ee

\textbf{Step 2. Estimation of $\mathcal E_G^{\mathrm{PDE}}[s]$.}
Subtracting \eqref{eq:AD} from the residual equation and applying the triangle inequality, we obtain
\be\begin{aligned}
 \Hnorm{\mathcal R_{\mathrm{PDE}}}{s}^2
 &\leq C\Hnorm{\pa_t(\theta-\wh{\theta})}{s}^2
 +C\Hnorm{u\cdot\na(\theta-\wh{\theta})}{s}^2
 \\
 &\quad+C\Hnorm{\Lambda^\alpha\theta-\Lambda_N^\alpha\wh{\theta}}{s}^2.
\end{aligned}\ee
The time derivative term satisfies
\begin{equation}
 \int_0^T\Hnorm{\pa_t(\theta-\wh{\theta})}{s}^2\,dt
 \leq C\HnormD{\theta-\wh{\theta}}{r}{[0,T]\times\T^d}^2.
\end{equation}
For the transport term, the Kato--Ponce product inequality \citep{kato1988,benyi2025} and the Sobolev embedding $H^{d/2+1}(\T^d)\subset L^\infty(\T^d)$ give, for $s>0$,
\be\begin{aligned}
 \Lnorm{\Lambda^s\big(u\cdot\na(\theta-\wh{\theta})\big)}{2}^2
 &\leq C\left(\Lnorm{\Lambda^su}{\infty}^2\Lnorm{\na(\theta-\wh{\theta})}{2}^2
 +\Lnorm{u}{\infty}^2\Lnorm{\Lambda^{s+1}(\theta-\wh{\theta})}{2}^2\right)
 \\
 &\leq C\Hnorm{u}{s+d/2+1}^2\Hnorm{\theta-\wh{\theta}}{s+1}^2.
\end{aligned}\ee
Also,
\begin{equation}
 \Lnorm{u\cdot\na(\theta-\wh{\theta})}{2}^2
 \leq\Lnorm{u}{\infty}^2\Lnorm{\na(\theta-\wh{\theta})}{2}^2.
\end{equation}
Combining these estimates, we deduce, for every $s\geq0$,
\begin{equation}
 \int_0^T\Hnorm{u\cdot\na(\theta-\wh{\theta})}{s}^2\,dt
 \leq C\sup_{0\leq t\leq T}\Hnorm{u(t)}{s+d/2+1}^2
 \HnormD{\theta-\wh{\theta}}{r}{[0,T]\times\T^d}^2.
\end{equation}
To control the diffusion term, we add and subtract $\Lambda_N^\alpha\theta$ and use Proposition~\ref{prop:ADoperatortail} to obtain
\be\begin{aligned}
 \Hnorm{\Lambda^\alpha\theta-\Lambda_N^\alpha\wh{\theta}}{s}^2
 &\leq2\Hnorm{\Lambda^\alpha\theta-\Lambda_N^\alpha\theta}{s}^2
 +2\Hnorm{\Lambda_N^\alpha(\theta-\wh{\theta})}{s}^2
 \\
 &\leq2(1+N^2)^{s+\alpha-m}\Hnorm{\theta}{m}^2
 +2\Hnorm{\theta-\wh{\theta}}{s+\alpha}^2
 \\
 &\leq2(1+N^2)^{s+\alpha-m}\Hnorm{\theta}{m}^2
 +2\Hnorm{\theta-\wh{\theta}}{s+2}^2.
\end{aligned}\ee

\textbf{Step 3. Conclusion.}
Combining the bounds in Steps 1 and 2 yields
\be\begin{aligned}
 \mathcal E_G^2[s]
 &\leq C\left(1+\sup_{0\leq t\leq T}\Hnorm{u(t)}{s+d/2+1}^2\right)
 \HnormD{\theta-\wh{\theta}}{r}{[0,T]\times\T^d}^2
 \\
 &\quad+C(1+N^2)^{s+\alpha-m}\int_0^T\Hnorm{\theta}{m}^2\,dt,
\end{aligned}\ee
where $C$ is independent of $N$ and the network. We first choose $N$ sufficiently large, since $m>s+\alpha$, and then apply Theorem~\ref{thm:ffn} or Theorem~\ref{thm:ftn} to make the approximation error sufficiently small. This proves the result.
\end{proof}

\beg{thm}[Total error estimate]\la{thm:ADtruncated}
Let $s\geq0$, $m>s+\alpha$, $N\in\N$, and $T>0$. For every $0\leq t\leq T$,
\be\begin{aligned}
 &\Hnorm{(\theta-\wh{\theta})(t)}{s}^2
 +2\int_0^t\Hnorm{\Lambda^{\alpha/2}S_N(\theta-\wh{\theta})}{s}^2\,d\tau
 \\
 &\quad\leq C_{s,d}\exp\left(t+C_{s,d}\int_0^t\Hnorm{u}{s+d/2+2}\,d\tau\right)
 \left(\mathcal E_G^2[s]+(1+N^2)^{s+\alpha-m}\int_0^T\Hnorm{\theta}{m}^2\,d\tau\right).
 \la{eq:ADtruncated}
\end{aligned}\ee
Consequently, $\mathcal E^2[s]$ is bounded by $T$ times the right-hand side at $t=T$. The constants are independent of $N$ and the network.
\end{thm}
\beg{proof}
Subtracting the residual equation from \eqref{eq:AD}, we have
\be\begin{aligned}
 &\pa_t(\theta-\wh{\theta})+u\cdot\na(\theta-\wh{\theta})
 +\Lambda_N^\alpha(\theta-\wh{\theta})
 \\
 &\quad=-\mathcal R_{\mathrm{PDE}}-(\Lambda^\alpha\theta-\Lambda_N^\alpha\theta).
 \la{eq:ADtruncatederror}
\end{aligned}\ee

\textbf{Step 1. $L^2$ total error estimate.}
Multiplying by $\theta-\wh{\theta}$ and integrating gives
\be\begin{aligned}
 &\fr12\fr{d}{dt}\Lnorm{\theta-\wh{\theta}}{2}^2
 +\int_{\T^d}\Lambda_N^\alpha(\theta-\wh{\theta})(\theta-\wh{\theta})\,dx
 \\
 &\quad=-\int_{\T^d}u\cdot\na(\theta-\wh{\theta})(\theta-\wh{\theta})\,dx
 \\
 &\qquad-\int_{\T^d}(\Lambda^\alpha\theta-\Lambda_N^\alpha\theta)(\theta-\wh{\theta})\,dx
 -\int_{\T^d}\mathcal R_{\mathrm{PDE}}(\theta-\wh{\theta})\,dx
 =:I+II+III.
\end{aligned}\ee
By Parseval's identity,
\begin{equation}
 \int_{\T^d}\Lambda_N^\alpha(\theta-\wh{\theta})(\theta-\wh{\theta})\,dx
 =(2\pi)^d\sum_{|k|\leq N}|k|^\alpha|\theta_k-\wh{\theta}_k|^2
 =\Lnorm{\Lambda^{\alpha/2}S_N(\theta-\wh{\theta})}{2}^2.
\end{equation}
The advective term vanishes, since integration by parts and $\na\cdot u=0$ give
\begin{equation}
 I=-\fr12\int_{\T^d}u\cdot\na|\theta-\wh{\theta}|^2\,dx
 =\fr12\int_{\T^d}(\na\cdot u)|\theta-\wh{\theta}|^2\,dx=0.
\end{equation}
For the remaining terms, H\"older's and Young's inequalities and Proposition~\ref{prop:ADoperatortail} yield
\be\begin{aligned}
 |II|
 &\leq\Lnorm{\Lambda^\alpha\theta-\Lambda_N^\alpha\theta}{2}\Lnorm{\theta-\wh{\theta}}{2}
 \\
 &\leq(1+N^2)^{\alpha-m}\Hnorm{\theta}{m}^2+\fr14\Lnorm{\theta-\wh{\theta}}{2}^2,
 \\
 |III|&\leq\Lnorm{\mathcal R_{\mathrm{PDE}}}{2}^2+\fr14\Lnorm{\theta-\wh{\theta}}{2}^2.
\end{aligned}\ee
Therefore,
\be\begin{aligned}
 &\fr{d}{dt}\Lnorm{\theta-\wh{\theta}}{2}^2
 +2\Lnorm{\Lambda^{\alpha/2}S_N(\theta-\wh{\theta})}{2}^2
 \\
 &\quad\leq\Lnorm{\theta-\wh{\theta}}{2}^2
 +2\Lnorm{\mathcal R_{\mathrm{PDE}}}{2}^2
 +2(1+N^2)^{\alpha-m}\Hnorm{\theta}{m}^2.
 \la{eq:ADLtwoenergy}
\end{aligned}\ee
Multiplying by $e^{-t}$ and integrating in time gives
\be\begin{aligned}
 &\Lnorm{(\theta-\wh{\theta})(t)}{2}^2
 +2\int_0^t\Lnorm{\Lambda^{\alpha/2}S_N(\theta-\wh{\theta})}{2}^2\,d\tau
 \\
 &\quad\leq e^t\left(\Lnorm{(\theta-\wh{\theta})(0)}{2}^2
 +2\int_0^t\Lnorm{\mathcal R_{\mathrm{PDE}}}{2}^2\,d\tau
 +2(1+N^2)^{\alpha-m}\int_0^t\Hnorm{\theta}{m}^2\,d\tau\right).
 \la{eq:ADsimple}
\end{aligned}\ee

\textbf{Step 2. $H^s$ total error estimate.}
We first take $s$ to be a positive integer. Applying $\Lambda^s$ to \eqref{eq:ADtruncatederror}, multiplying by $\Lambda^s(\theta-\wh{\theta})$, and integrating spatially, we obtain
\be\begin{aligned}
 &\fr12\fr{d}{dt}\Lnorm{\Lambda^s(\theta-\wh{\theta})}{2}^2
 +\Lnorm{\Lambda^{s+\alpha/2}S_N(\theta-\wh{\theta})}{2}^2
 \\
 &\quad=-\int_{\T^d}\Lambda^s\big(u\cdot\na(\theta-\wh{\theta})\big)\Lambda^s(\theta-\wh{\theta})\,dx
 \\
 &\qquad-\int_{\T^d}\Lambda^s(\Lambda^\alpha\theta-\Lambda_N^\alpha\theta)\Lambda^s(\theta-\wh{\theta})\,dx
 \\
 &\qquad-\int_{\T^d}\Lambda^s\mathcal R_{\mathrm{PDE}}\Lambda^s(\theta-\wh{\theta})\,dx
 =:I+II+III.
\end{aligned}\ee
When $s=1$, expanding the gradient gives, with summation over $i,j$,
\be\begin{aligned}
 |I|
 &=\left|\int_{\T^d}(\pa_i u_j)\pa_j(\theta-\wh{\theta})\pa_i(\theta-\wh{\theta})\,dx
 +\fr12\int_{\T^d}u\cdot\na|\na(\theta-\wh{\theta})|^2\,dx\right|
 \\
 &\leq\Lnorm{\na u}{\infty}\Lnorm{\na(\theta-\wh{\theta})}{2}^2,
\end{aligned}\ee
since the second integral vanishes. When $s\geq2$, we subtract the vanishing integral of $u\cdot\na\Lambda^s(\theta-\wh{\theta})$ against $\Lambda^s(\theta-\wh{\theta})$. The Kato--Ponce commutator inequality, H\"older's inequality, and Sobolev embedding then give
\be\begin{aligned}
 |I|
 &=\left|\int_{\T^d}\left[\Lambda^s\big(u\cdot\na(\theta-\wh{\theta})\big)
 -u\cdot\na\Lambda^s(\theta-\wh{\theta})\right]\Lambda^s(\theta-\wh{\theta})\,dx\right|
 \\
 &\leq C\Lnorm{\Lambda^s(\theta-\wh{\theta})}{2}
 \left(\Lnorm{\na u}{\infty}\Lnorm{\Lambda^s(\theta-\wh{\theta})}{2}
 +\Lnorm{\Lambda^su}{\infty}\Lnorm{\na(\theta-\wh{\theta})}{2}\right)
 \\
 &\leq C\Hnorm{u}{s+d/2+1}\Lnorm{\Lambda^s(\theta-\wh{\theta})}{2}^2.
 \la{eq:ADtransport}
\end{aligned}\ee
Here $\Lnorm{\na(\theta-\wh{\theta})}{2}\leq\Lnorm{\Lambda^s(\theta-\wh{\theta})}{2}$ follows directly from the Fourier weights for $s\geq1$ and does not require a zero mean. The $L^\infty$--$L^2$ choice in the second product makes the estimate valid in every dimension $d$.

For the second and third terms, Proposition~\ref{prop:ADoperatortail} and Young's inequality give
\be\begin{aligned}
 |II|
 &\leq\Lnorm{\Lambda^s(\Lambda^\alpha\theta-\Lambda_N^\alpha\theta)}{2}
 \Lnorm{\Lambda^s(\theta-\wh{\theta})}{2}
 \\
 &\leq(1+N^2)^{s+\alpha-m}\Hnorm{\theta}{m}^2
 +\fr14\Lnorm{\Lambda^s(\theta-\wh{\theta})}{2}^2,
 \\
 |III|&\leq\Lnorm{\Lambda^s\mathcal R_{\mathrm{PDE}}}{2}^2
 +\fr14\Lnorm{\Lambda^s(\theta-\wh{\theta})}{2}^2.
\end{aligned}\ee
Combining the estimates yields
\be\begin{aligned}
 &\fr{d}{dt}\Lnorm{\Lambda^s(\theta-\wh{\theta})}{2}^2
 +2\Lnorm{\Lambda^{s+\alpha/2}S_N(\theta-\wh{\theta})}{2}^2
 \\
 &\quad\leq\left(1+C_{s,d}\Hnorm{u}{s+d/2+1}\right)
 \Lnorm{\Lambda^s(\theta-\wh{\theta})}{2}^2
 \\
 &\qquad+2\Lnorm{\Lambda^s\mathcal R_{\mathrm{PDE}}}{2}^2
 +2(1+N^2)^{s+\alpha-m}\Hnorm{\theta}{m}^2.
\end{aligned}\ee
We add \eqref{eq:ADLtwoenergy} and apply Gronwall's inequality. Since
\begin{equation}
 \Hnorm{\theta-\wh{\theta}}{s}^2
 \simeq_s\Lnorm{\theta-\wh{\theta}}{2}^2+\Lnorm{\Lambda^s(\theta-\wh{\theta})}{2}^2,
\end{equation}
the resulting estimate proves \eqref{eq:ADtruncated} for integer $s$. Retaining the $L^2$ estimate is necessary here to control the mean of the error.

For noninteger $s$, we interpolate the integer-order estimates for the linear equation \eqref{eq:ADtruncatederror}, first with an arbitrary forcing in place of its right-hand side. At each fixed $t$, its solution operator maps the initial data and the forcing to the solution at time $t$ and $\Lambda^{\alpha/2}S_N$ of the solution on $[0,t]$. Interpolation of these Sobolev spaces gives the same estimate at order $s$, uniformly in $N$. The velocity norms at the adjacent integer orders are bounded by $\Hnorm{u}{s+d/2+2}$. Substituting the actual forcing and applying Proposition~\ref{prop:ADoperatortail} at order $s$ proves the stated bound. Finally, integrating the estimate for the value at each time gives the bound for $\mathcal E^2[s]$.
\end{proof}

\section{Numerical Experiments}
\la{sec:numerical}

We test four predictions of the theory: the role of the feature map (Section~\ref{sec:ffn}), the boundary mismatch of Fourier truncation (Section~\ref{sec:ftn}), the effect of exact periodicity and incompressibility in a physics-informed loss for the Navier--Stokes equations (Section~\ref{sec:NS}), and the operator-truncation error for the fractional advection--diffusion equation (Section~\ref{sec:fractional}).

\subsection{Setup}
\la{subsec:numerical-setup}

The spatial domain is $\T^2$, represented by $[-\pi,\pi]^2$, and the time interval is $[0,1]$. All networks have three hidden layers of width $48$ with hyperbolic tangent activation. Training uses double precision, Adam with a cosine learning-rate schedule from $10^{-3}$ to $5\times10^{-5}$, and then L-BFGS with a strong Wolfe line search. Fourier cutoffs are Euclidean, $|k|\leq N$. In the PDE experiments both constructions are realized as Fourier polynomials: the Fourier Feature Network is sampled on a uniform grid and its coefficients are obtained by the trapezoidal rule, while the coefficients of the Fourier Truncation Network $S_N(\wh q)$ are computed by tensor Gauss--Legendre quadrature, so that the boundary effects of Section~\ref{sec:ftn} are retained. Time derivatives are computed by forward-mode automatic differentiation. For a target $q$ and an approximation $\wh q$ we report the relative errors $\varepsilon_0=\norm{q-\wh q}{L^2}/\norm{q}{L^2}$ and $\varepsilon_1=\norm{q-\wh q}{H^1}/\norm{q}{H^1}$; for the PDE examples the norms are taken over space and time and $\varepsilon_1$ includes the time derivative. Errors are evaluated on points or times distinct from those used in training. Tables report means over three initializations (two in Section~\ref{subsec:numerical-fractional}).

\subsection{Choice of periodic features}
\la{subsec:numerical-features}

We fit the target $q(x)=\exp(\cos x_1+\tfrac12\sin x_2)$, for which $q(0,x_2)\neq q(\pi,x_2)$, by the sine--cosine construction \eqref{eq:standardfeatures} with $H\in\{1,4\}$ harmonics per coordinate, the sine-only construction \eqref{eq:sinefeatures} with $H\in\{1,2,4\}$, the Fourier Truncation Network with $N=12$ and $48$ Gauss--Legendre nodes per coordinate, and an unconstrained network on the box. Each model is trained for $6000$ Adam and $500$ L-BFGS iterations on $4096$ uniformly sampled points, either on the values alone ($L^2$ loss) or on the values and the gradient ($H^1$ loss), and evaluated on a $128\times128$ cell-centred grid. Table~\ref{tab:features} and Figure~\ref{fig:features} summarize the results.

\begin{table}[t]
\centering\small
\setlength{\tabcolsep}{4pt}
\begin{tabular}{lccccc}
\toprule
 & \multicolumn{2}{c}{$L^2$ loss} & \multicolumn{2}{c}{$H^1$ loss} & \\
\cmidrule(lr){2-3}\cmidrule(lr){4-5}
Construction & $\varepsilon_0$ & $\varepsilon_1$ & $\varepsilon_0$ & $\varepsilon_1$ & periodicity mismatch \\
\midrule
sine--cosine, $H=1$ & $3.97\!\times\!10^{-4}$ & $2.01\!\times\!10^{-3}$ & $6.69\!\times\!10^{-5}$ & $3.51\!\times\!10^{-4}$ & $3.18\!\times\!10^{-16}$ \\
sine--cosine, $H=4$ & $7.91\!\times\!10^{-4}$ & $8.26\!\times\!10^{-3}$ & $1.15\!\times\!10^{-4}$ & $1.13\!\times\!10^{-3}$ & $2.99\!\times\!10^{-16}$ \\
sine only, $H=1$ & $5.73\!\times\!10^{-1}$ & $7.76$ & $5.30\!\times\!10^{-1}$ & $6.43\!\times\!10^{-1}$ & $1.18\!\times\!10^{-14}$ \\
sine only, $H=2$ & $9.57\!\times\!10^{-3}$ & $9.27\!\times\!10^{-1}$ & $2.08\!\times\!10^{-1}$ & $2.57$ & $5.99\!\times\!10^{-13}$ \\
sine only, $H=4$ & $1.40\!\times\!10^{-2}$ & $3.53\!\times\!10^{-1}$ & $2.10\!\times\!10^{-1}$ & $2.98$ & $3.19\!\times\!10^{-13}$ \\
Truncation, $N=12$ & $2.23\!\times\!10^{-3}$ & $9.97\!\times\!10^{-3}$ & $5.27\!\times\!10^{-4}$ & $2.13\!\times\!10^{-3}$ & $1.86\!\times\!10^{-17}$ \\
unconstrained MLP & $2.21\!\times\!10^{-3}$ & $1.10\!\times\!10^{-2}$ & $4.04\!\times\!10^{-4}$ & $1.80\!\times\!10^{-3}$ & $7.87\!\times\!10^{-3}$ \\
\bottomrule
\end{tabular}
\caption{Approximation of $q=\exp(\cos x_1+\frac12\sin x_2)$. Relative errors, mean over three initializations. The last column is the largest root-mean-square difference of the output across the faces $x_1=\pm\pi$ over all runs. The variation between initializations is below $35\%$ of the mean except for the sine-only networks with $H=2,4$, whose $\varepsilon_1$ ranges over $[0.10,2.2]$ ($L^2$ loss) and $[1.0,4.6]$ ($H^1$ loss).}
\la{tab:features}
\end{table}

\begin{figure}[t]
\centering
\includegraphics[width=0.66\textwidth]{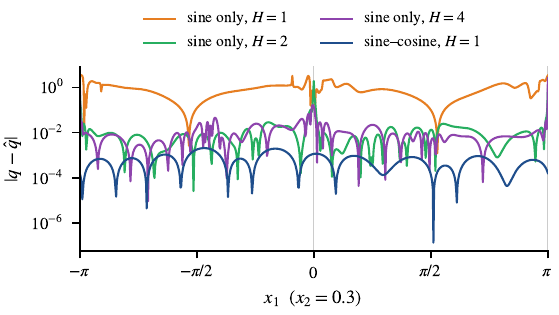}
\caption{Pointwise error along $x_2=0.3$ ($L^2$ loss, first initialization). Sine-only networks take equal values at $x_1=0,\pm\pi$, where their error concentrates.}
\la{fig:features}
\end{figure}

The results follow the three regimes of Section~\ref{sec:ffn}. With one sine harmonic, every network depends on $x$ only through $(\sin x_1,\sin x_2)$ and is invariant under $x_j\mapsto\pi-x_j$. The best $L^2$ approximation of $q$ by such functions is its symmetrization, whose relative error equals $\bigl((I_0(2)-1)/(2I_0(2))\bigr)^{1/2}\approx0.530$, where $I_0$ is the modified Bessel function. The trained networks attain this lower bound: $\varepsilon_0=0.530$ with the $H^1$ loss. With two or four sine harmonics the $L^2$ error drops to about $10^{-2}$, consistent with Theorem~\ref{thm:sine}, but the $H^1$ error does not: it stays between $0.35$ and $3$ with either loss, and in these runs training on the gradient increases both errors. Proposition~\ref{prop:obstruction} explains why the $H^1$ error cannot tend to zero: approximation in $H^s$, $s>1/2$, would force the traces of the approximation on $x_1=0$ and $x_1=\pi$ to approach those of $q$, but all sine-only networks have equal traces there, and the error concentrates there (Figure~\ref{fig:features}). The sine--cosine construction is the most accurate. For this target and training budget, one harmonic gives smaller errors than four; Theorem~\ref{thm:ffn} guarantees that one harmonic suffices but does not predict this ordering. The Fourier Truncation Network reaches the accuracy of the unconstrained network while being exactly periodic, whereas the unconstrained network has a periodicity mismatch of up to $8\times10^{-3}$. For every construction except the sine-only ones, the $H^1$ loss reduces $\varepsilon_1$ by a factor between $4.5$ and $7.5$.

\subsection{Boundary mismatch of Fourier truncation}
\la{subsec:numerical-boundary}

Figure~\ref{fig:boundary}(a) shows the commutator $S_N\pa_{x_1}^m f-\pa_{x_1}^mS_Nf$ for $f=q+x_1$, whose value jumps across $x_1=\pm\pi$, and for $f=q+x_1^2$, whose value is continuous but whose first derivative jumps, computed with $400$ Gauss--Legendre nodes per coordinate. For $m=1$ and a value jump, the normalized squared norm equals $2N+1$ to twelve digits for every $N$, so the bound of Proposition~\ref{prop:first-boundary-identity} is attained. For $m=2$ the growth rates are $N^3$ for a value jump and $N$ for a derivative jump, the exponents $2m-2r-1$ of Corollary~\ref{cor:boundaryestimate} with $r=0$ and $r=1$; for a derivative jump and $m=1$ the commutator vanishes up to rounding.

Figure~\ref{fig:boundary}(b) shows the practical consequence. An unconstrained network $\wh g$ is fitted to $q$ on the box (values only) and truncated afterwards. Its root-mean-square jump across $x_1=\pm\pi$ is $4.7\times10^{-3}$. The $L^2$ error of $S_N\wh g$ is essentially independent of $N$ once $N\geq4$, but the $H^1$ error grows slowly and the $H^2$ error grows from $1.2\times10^{-2}$ at $N=4$ to $0.20$ at $N=64$. Increasing the cutoff therefore degrades higher-order accuracy unless the face mismatch is controlled, which is why the Fourier Truncation Network is trained with $S_N$ inside the loss rather than truncated after training.

\begin{figure}[t]
\centering
\includegraphics[width=\textwidth]{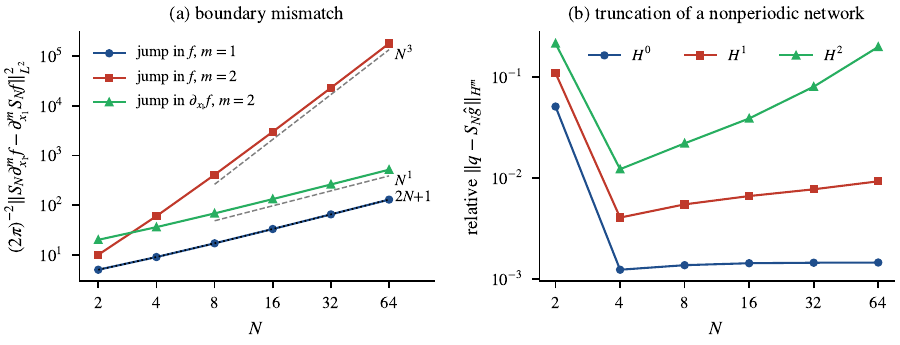}
\caption{(a) Normalized commutator norms for a value jump ($m=1,2$) and a derivative jump ($m=2$); the dotted line is $2N+1$ and dashed lines indicate $N^3$ and $N$. (b) Relative $H^m$ errors of $S_N\wh g$, with $\wh g$ trained on the box.}
\la{fig:boundary}
\end{figure}

\subsection{Navier--Stokes equations}
\la{subsec:numerical-ns}

We solve \eqref{eq:NS} with $\nu=0.01$ on $[0,1]\times\T^2$. The initial velocity is $u_0=(\pa_{x_2}\psi_0,-\pa_{x_1}\psi_0)$ for a random stream function with Fourier modes $1\leq|k|\leq4$ and amplitudes proportional to $|k|^{-2}$, normalized so that $\max|u_0|=1$. Unlike the Taylor--Green vortex, the nonlinear term is not balanced by the pressure, and energy is transferred to higher modes. The reference solution is computed by a pseudo-spectral method on a $128\times128$ grid with $2/3$ dealiasing and integrating-factor Runge--Kutta time stepping; truncating it to $|k|\leq12$ changes it by a relative $L^2$ amount of $1.3\times10^{-4}$.

Both constructions use $\PP_{12}$, are exactly periodic and divergence-free, and eliminate the pressure through the projected momentum equation (see the remarks following Theorem~\ref{thm:NShigher}). The feature network uses four harmonics on a $32\times32$ grid and the truncation network $32$ Gauss--Legendre nodes per coordinate. The residual $\pa_t\wh u+\PP(\wh u\cdot\na\wh u)-\nu\Delta\wh u$ is computed without aliasing on a $52\times52$ grid. The loss is the space-time $L^2$ or $H^1$ norm of the residual (the latter including its time derivative) plus ten times the corresponding norm of the initial error. Eight stratified times are resampled every $20$ Adam iterations, and L-BFGS uses $12$ fixed times; the budget is $2500$ Adam and $700$ L-BFGS iterations. As a baseline we train a standard physics-informed network $(t,x)\mapsto(u,p)$ of the same size on the momentum residual, with penalty terms for the divergence, ten times the initial error, and the mismatch of values and first derivatives on opposite faces. It uses the same number of network evaluations per iteration ($8192$ collocation points) and the same budget. Errors are measured on a $64\times64$ grid at $31$ times.

\begin{table}[t]
\centering\small
\begin{tabular}{llccccc}
\toprule
Construction & loss & $\varepsilon_0$ & $\varepsilon_1$ & $\max|\na\cdot\wh u|$ & parameters & time [s] \\
\midrule
Feature & $L^2$ & $9.48\!\times\!10^{-3}$ & $2.81\!\times\!10^{-2}$ & $7.77\!\times\!10^{-16}$ & 5666 & 127 \\
Truncation & $L^2$ & $3.72\!\times\!10^{-2}$ & $9.38\!\times\!10^{-2}$ & $2.00\!\times\!10^{-15}$ & 4994 & 117 \\
soft PINN & $L^2$ & $9.04\!\times\!10^{-2}$ & $1.69\!\times\!10^{-1}$ & $1.47\!\times\!10^{-1}$ & 5043 & 144 \\
Feature & $H^1$ & $6.36\!\times\!10^{-3}$ & $1.40\!\times\!10^{-2}$ & $6.66\!\times\!10^{-16}$ & 5666 & 222 \\
Truncation & $H^1$ & $1.79\!\times\!10^{-2}$ & $3.90\!\times\!10^{-2}$ & $2.36\!\times\!10^{-15}$ & 4994 & 203 \\
\bottomrule
\end{tabular}
\caption{Navier--Stokes equations with multi-mode initial data. Relative space-time errors of the velocity, mean over three initializations; the variation between initializations is below $8\%$ of the mean. Times are per run on one NVIDIA RTX 2080 Ti.}
\la{tab:ns}
\end{table}

\begin{figure}[t]
\centering
\includegraphics[width=0.72\textwidth]{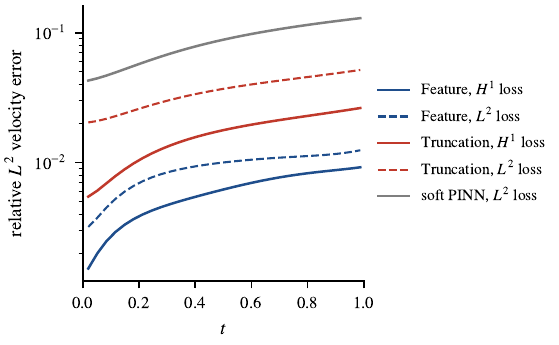}
\caption{Relative $L^2$ velocity error as a function of time, mean over three initializations.}
\la{fig:ns}
\end{figure}

Table~\ref{tab:ns} and Figure~\ref{fig:ns} show that, with the same $L^2$ loss, the exactly constrained networks are more accurate than the penalty formulation by factors of $9.5$ (feature network) and $2.4$ (truncation network) in $\varepsilon_0$, at comparable cost. Their divergence is at the level of rounding, whereas the baseline has pointwise divergence up to $0.15$ and a periodicity mismatch of $7.6\times10^{-3}$. Training with the $H^1$ loss, whose objective contains the spatial $H^1$ residual and initial error that make up $\mathcal E_G[1]$ in Theorem~\ref{thm:NShigher} together with the time derivative of the residual and a weight on the initial term, reduces $\varepsilon_1$ by a further factor of $2.0$ and $2.4$. In all cases the error is far above the truncation level $1.3\times10^{-4}$, so the cutoff does not account for it; finite network capacity, sampling, and optimization all contribute. For the Taylor--Green vortex, the same $H^1$-trained constructions with $N=8$ reach $\varepsilon_1=0.48\%$ (feature network) and $0.28\%$ (truncation network); it is less informative, since its nonlinear term is a gradient.

\subsection{Fractional advection--diffusion with operator truncation}
\la{subsec:numerical-fractional}

We solve \eqref{eq:AD} with $\alpha=1$, the divergence-free velocity $u=(\sin x_2,\cos x_1)$, and $\theta_0(x)=P_r(x_1)P_r(x_2)$, where $P_r$ is the Poisson kernel with $r=0.6$. The Fourier coefficients of $\theta_0$ are $r^{|k_1|+|k_2|}$, so $\Lambda^\alpha_N\theta\neq\Lambda^\alpha\theta$ for every $N$ and the operator-truncation term of Theorem~\ref{thm:ADtruncated} is nonzero. Both constructions represent $\wh\theta$ with spatial cutoff $M=24$ and are trained, for $N\in\{1,2,4,8,16\}$, on the residual $\pa_t\wh\theta+u\cdot\na\wh\theta+\Lambda^\alpha_N\wh\theta$ with the $H^1$ loss and budget of Section~\ref{subsec:numerical-ns}. Errors are measured against the solution $\theta$ of the full equation. We also solve the truncated equation pseudo-spectrally; its distance to $\theta$ is the truncation error.

\begin{figure}[t]
\centering
\includegraphics[width=\textwidth]{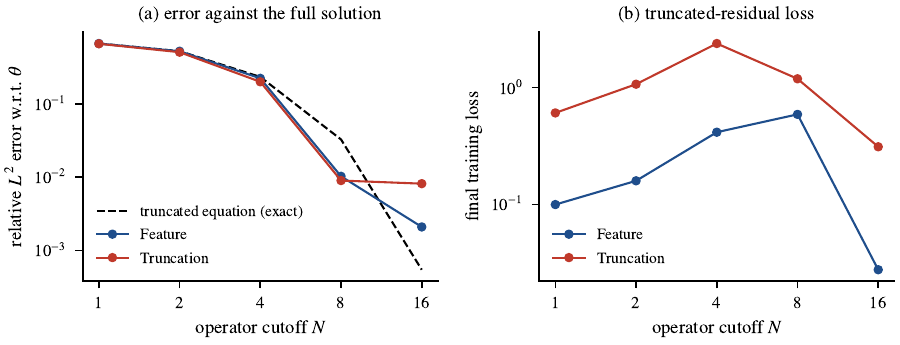}
\caption{(a) Relative $L^2$ error with respect to the solution of the full equation for networks trained with the truncated operator $\Lambda^\alpha_N$, and the error of the exact solution of the truncated equation. (b) Final training loss. Means over two initializations.}
\la{fig:fractional}
\end{figure}

The truncated equation's error decreases geometrically in $N$, by factors of $7.1$ from $N=4$ to $8$ and $60$ from $N=8$ to $16$, which match $r^{-4}\approx7.7$ and $r^{-8}\approx60$; for analytic data this is the form taken by the tail in Theorem~\ref{thm:ADtruncated}. For $N\leq4$ the network error agrees with this truncation error to within $15\%$ (Figure~\ref{fig:fractional}(a)), although the training loss remains of order one (Figure~\ref{fig:fractional}(b)). For $N=16$ the network error, $1.4$--$2.8\times10^{-3}$ for the feature network and $7$--$9\times10^{-3}$ for the truncation network, exceeds the truncation error, so other sources of error dominate. At $N=8$ the network error, about $10^{-2}$, is a factor of three below the error of the exact truncated solution. The training loss is then large (Figure~\ref{fig:fractional}(b)), so the networks do not solve the truncated equation accurately; a possible explanation is that they do not represent the modes $N<|k|\leq M$, which the truncated operator leaves undamped. These observations are consistent with Theorem~\ref{thm:ADtruncated}, which bounds the error by the sum of the generalization and truncation terms, and they suggest choosing the operator cutoff $N$ comparable to the spatial resolution $M$ of the network.

\section{Concluding Remarks}
\la{sec:conclusion}

In this paper, we established approximation theorems for two neural network constructions that strictly impose periodicity. For the standard Fourier Feature Networks, one sine and one cosine feature per periodic variable suffice to approximate a smooth target together with its derivatives. For the sine-only construction, we proved approximation in $L^p$, $1\leq p<\infty$, in the periodic variables, with derivatives in the nonperiodic variables, and identified an obstruction to approximation of arbitrary targets in spatial $H^s$ for $s>1/2$. For Fourier Truncation Networks, Bessel's inequality gives approximation in $H^m$ for every integer $m\geq0$, without requiring the underlying network to be periodic. Successive integrations by parts then describe how the mismatch of its values and derivatives on opposite faces enters the difference between projection and differentiation. The truncated Leray projector then yields periodic, divergence-free approximations in the same spaces.

We then applied these results to the two-dimensional Navier--Stokes system and the fractional advection--diffusion equation. For both constructions, we proved the existence of approximations with arbitrarily small generalization error and derived estimates relating the residuals to the solution error. The main estimates use full $H^s$ norms and do not require the spatial mean of the approximation to equal that of the solution. For Navier--Stokes, we used separate velocity and pressure networks and obtained total error estimates for the velocity; the Leray projector also permits a formulation without a pressure network. For the fractional equation, we started with the truncated residual and retained the error caused by truncating the fractional Laplacian. For Navier--Stokes, an $\dot H^{-1}$ residual also suffices.

The numerical experiments confirm the dichotomy between sine--cosine and sine-only features, including the $L^2$ lower bound for a single sine harmonic and the failure of $H^1$ approximation for several harmonics, and show that the boundary-mismatch bound of Proposition~\ref{prop:first-boundary-identity} is attained. For the Navier--Stokes equations with multi-mode initial data, the exactly periodic and divergence-free constructions were several times more accurate than a penalty formulation of comparable size and cost in our experiments. For fractional advection--diffusion, the error is close to the operator-truncation error for small cutoffs, while for large cutoffs the truncation error no longer accounts for the observed error.

Further questions include quantitative bounds on the number of network parameters, the choice of Fourier cutoffs during training, the spatial Sobolev approximation properties of sine-only features for $0<s\leq1/2$, and residual losses in negative Sobolev norms.

\acks{L.C. was partially supported by the National Key Research and Development Program of China (2021YFA1003001) and the NSFC grant 12271537. E.A. and J.G. were partially supported by the University Research Board (URB) of the American University of Beirut under Grant No. 104752. R.H. and X.Y. were partially supported by the ONR grant N00014-24-1-2432, the Simons Foundation (MP-TSM-00002783), and the NSF grant DMS-2420988. The authors declare that they have no conflict of interest.}

\vskip 0.2in
\noindent\textbf{Data Availability Statement.} The code and the numerical results that support the findings of this study are available from the corresponding author upon reasonable request.
\vskip 0.2in
\noindent\textbf{Declaration on the use of generative AI.} The first draft of the manuscript was written exclusively by the authors in the period from November 2025 to August 2026. We then used Claude Opus 5.5 and ChatGPT Astra 6 to check for mathematical errors and to obtain minor generalizations.
The authors take full responsibility for the manuscript.

\bibliography{bibliography}
\end{document}